\documentclass{amsart}
\usepackage[sorted-cites]{amsrefs}
\usepackage{amsfonts}
\usepackage{amsmath}
\usepackage{amssymb}
\usepackage{hyperref}
\usepackage{enumitem}
\usepackage{booktabs}
\hypersetup{hidelinks,pdftitle={Conformally K\"ahler Ricci Shrinkers with Isoparametric Potential},pdfauthor={Nguyen Dung, Ernani Ribeiro Jr, Hung Tran}}

\numberwithin{equation}{section}

\newtheorem{theorem}{Theorem}[section]
\newtheorem{proposition}[theorem]{Proposition}
\newtheorem{lemma}[theorem]{Lemma}
\newtheorem{corollary}{Corollary}
\newtheorem{maintheorem}{Theorem}

\newtheorem{remark}{\bf Remark}

\newcommand{\Ric}{\operatorname{Ric}}
\newcommand{\Hess}{\operatorname{Hess}}
\newcommand{\Area}{\operatorname{Area}}
\newcommand{\R}{\mathbb R}
\newcommand{\C}{\mathbb C}
\newcommand{\CP}{\mathbb{CP}}
\newcommand{\vt}{\vartheta}
\newcommand{\cE}{\mathcal E}
\newcommand{\cZ}{\mathcal Z}

\title[Conformally K\"ahler Ricci Shrinkers]{Conformally K\"ahler Ricci Shrinkers\\ with Isoparametric Potential}

\author{Nguyen Dung}
\author{Ernani Ribeiro Jr}
\author{Hung Tran}

\address{Faculty of Mathematics, Informatics, and Mechanics, Vietnam National University, University of Science at Hanoi, Vietnam}
\email{dungmath@vnu.edu.vn\,\,\,\&  dungmath@gmail.com}

\address{Departamento  de Matem\'atica, Universidade Federal do Cear\'a, 60455-760, Fortaleza, Brazil}
\email{ernani@mat.ufc.br}

\address{Department of Mathematics and Statistics, Texas Tech University, Lubbock, TX 79409} \email{hung.tran@ttu.edu}

\thanks{E. Ribeiro Jr was partially supported by CNPq/Brazil - 305128/2025-6 and 351492/2025-9.}


\date{\today}

\begin{document}
\begin{abstract}
We prove that the Feldman--Ilmanen--Knopf (FIK) shrinker is the only complete, noncompact, locally irreducible four-dimensional gradient shrinking Ricci soliton that is conformally K\"ahler and has a non\-cons\-tant leafwise transnormal potential. In the normali\-za\-tion $\Ric+\Hess f=g/2$, its zero section has area $4\pi$. We also characterize the FIK shrinker as the unique
complete, noncompact, locally irreducible four-dimensional
gradient Ricci shrinker of cohomogeneity one, without prescribing the acting group or assuming a complex structure.
\end{abstract}

\maketitle

\section{Introduction}\label{sec:intro}
A smooth, complete Riemannian manifold $(M^n,g)$ is called a \emph{gradient shrinking Ricci soliton} (GSRS), or \emph{Ricci shrinker}, if there exists a smooth potential function $f$ on $M^n$ satisfying
\begin{equation}\label{eq:soliton}
	\Ric+\Hess f=\frac12\,g,
\end{equation} where $\Ric$ denotes the Ricci tensor of the metric $g$ and $\Hess f$ is the Hessian of $f$. Gradient Ricci solitons, introduced by Hamilton \cite{Ham88}, are self-similar solutions to the Ricci flow \cite{Hamilton1} and arise naturally as singularity models \cite{Hamilton2}. Their role became central in Perelman's work on the Poincar\'e and geometrization conjectures \cites{Perelman1,Perelman2,Perelman3}, where singularities are analyzed through blow-up limits and $\kappa$-solutions, and GSRS appear as their asymptotic models. In particular, GSRS frequently occur as Type~I blow-up limits of the Ricci flow \cites{Xiaodong2,EMT,Naber,Sesum}. By Bamler's works \cites{Bamler2,Bamler1}, every tangent flow at a singular point of a Ricci flow on a closed manifold is modeled on a possibly singular GSRS. Their geometry and topology have been the subject of extensive investigation over the past decades; see, e.g., \cites{Bamler1,Cifarelli,CaoChen,CRZ,CZ,CH,CRW,CWZ,Che09,CZ10,CFSZ,CRT,ELM,FIK,FLGR,LW26,MS,MW,MW2,Naber,Ni}, the surveys \cites{caoALM11,CaoTranSurvey} and the references therein.

In low dimensions, their structure is particularly rigid. Hamilton \cites{Hamilton2} proved that any two-dimensional GSRS is isometric either to the Gaussian plane $\R^2$ or to a quotient of the round sphere $\mathbb S^2$; see \cite{caoALM11} and the references therein. In dimension three, results of Ivey \cite{Ivey}, Perelman \cite{Perelman2}, Naber \cite{Naber}, Ni--Wallach \cite{Ni}, and Cao--Chen--Zhu \cite{CaoA} show that any GSRS is isometric to a finite quotient of one of the model spaces $\mathbb S^3$, $\R^3$, or $\mathbb S^2\times\R$. In dimension four, the first non-Einstein example of a compact GSRS is the $U(2)$-invariant K\"ahler metric on $\CP^2\sharp(-\CP^2)$, found independently by H.-D.~Cao \cite{Cao1} and Koiso \cite{Ko}; here $(-\CP^2)$ denotes $\CP^2$ with the opposite orientation. Later, Wang and Zhu \cite{WZ04} constructed a toric K\"ahler--Ricci shrinker on $\CP^2\sharp2(-\CP^2)$. Among noncompact examples are the product $\mathbb S^2\times\R^2\simeq \CP^1\times\C$; the Feldman--Ilmanen--Knopf (FIK) shrinker on $\mathcal O(-1)\to\CP^1$, which is the four-dimensional member of a family of $U(n)$-invariant shrinkers asymptotic to cones \cite{FIK}; and the toric shrinker of Bamler, Cifarelli, Conlon and Deruelle \cite{BCCD} on the blow-up of $\C\times\CP^1$.

The classification problem remains open in dimension four. Several partial classifications impose conditions on the Weyl tensor $W$. For instance, every complete, locally conformally flat (i.e., $W=0$) four-dimensional GSRS is isometric to a finite quotient of $\mathbb S^4$, $\R^4$ or $\mathbb S^3\times\R$ \cites{ELM,Ni,Zha09,PW2,CWZ,MS}. Classification results also hold under weaker conditions, such as harmonic Weyl tensor (i.e., $\delta W=0$) \cites{FLGR,MS}, half-conformal flatness (i.e., $W^+=0$) for a suitable orientation \cite{CW15}, harmonic self-dual Weyl tensor (i.e., $\delta W^+=0$) \cites{Wu,CMM} and Bach flatness \cite{CaoChen}, as well as pinching conditions on $W^+$ \cites{CRZ,CRT,CRW}; see also \cites{Catino,Zhang2,CaoTran1}. Curvature decay gives a different kind of information. Munteanu--Wang \cite{MW} proved that a complete four-dimensional GSRS whose scalar curvature tends to zero at infinity is smoothly asymptotic to a cone; see also \cites{MW17,CDS,CRZ,KW}. In another direction, a result of Cheng and Zhou \cite{CZ}, together with the work of Fern\'andez-L\'opez and Garc\'ia-R\'io \cite{Fl-Gr}, classifies four-dimensional GSRS with constant scalar curvature.

All known examples of nontrivial (irreducible and non-Einstein) four-dimensional GSRS are K\"ahler, and the K\"ahler ones are classified by \cites{LW26,BCCD,CDS,CCD}; see also \cites{CRZ,CRT,CRW,TZ1,TZ2,Tran2025,Tran2026,Tran2026B} for related results. It is therefore intriguing to ponder the next best scenario: the metric is only conformal to a K\"ahler metric. Derdzi\'nski's work \cite{Derdzinski} relates the conformally K\"ahler condition to the Weyl tensor, which gives an interplay between complex geometry and conformal curvature decomposition. 
\begin{quote}\itshape
	Under what additional condition must a conformally K\"ahler\\ shrin\-king Ricci soliton itself be K\"ahler?
\end{quote}
Here we address this question by imposing a natural restriction on the potential function. A smooth function is called transnormal if the norm of its gradient is constant on its level sets. It turns out that the potential of a GSRS with constant scalar curvature is transnormal, and so is the potential of every known example with cohomogeneity one symmetry. Moreover, the third author showed that a transnormal potential is automatically isoparametric \cite{Tran2026}. Without assuming irreducibility, eve\-ry known four-dimensional GSRS is either K\"ahler or has constant scalar curvature; see also \cites{LW26,CZ,Fl-Gr,CRT}. In the steady case, \cite{RT} classified the conformally K\"ahler solitons with leafwise transnormal potential. Thus, our standing hypothesis is the following.

\begin{equation*}
\text{\rm\textbf{(H)}} :=
\left\{
\vcenter{\hbox{%
\begin{minipage}{0.84\textwidth}
\raggedright
\begin{itemize}
\setlength{\itemsep}{6pt}
\setlength{\topsep}{1pt}
\setlength{\parsep}{1pt}

\item There exist a complex structure $J$ and a smooth function $u$ on $M$ such that $e^{2u}g$ is K\"ahler.

\item The potential $f$ is nonconstant and leafwise transnormal, that is, $|\nabla f|^2$ is constant on each connected component $\Sigma$ of each regular level set of $f$.
\end{itemize}
\end{minipage}%
}}
\right.
\end{equation*}

Nothing is assumed at the critical level sets of $f$, and $|\nabla f|^2$ may a priori take different values on different components of one level set. A posteriori, $|\nabla f|^2$ is a function of $f.$ As we will see later, the proof shows that both are functions of the distance to the zero section, and that $f$ has no critical points off the zero section (Lemma~\ref{lem:monotone}); the proof of the latter uses the spectral gap of the drifted Laplacian, not a hypothesis on $f$.

Our first main result is the following rigidity/uniqueness theorem.

\begin{maintheorem}\label{thm:main}
Let $(M^4,\,g,\,f)$ be a complete, noncompact, locally irreducible GSRS satisfying \textup{\textbf{(H)}}. Then $M^4$ is isometric to the FIK shrinker. In particular, $M^4$ is the total space of $\mathcal O(-1)\to\CP^1$, and the zero section $N$, which is the minimum set of $f$, has area $4\pi$.
\end{maintheorem}
\begin{remark}\label{rem:discussmain}
	Thus, among complete, noncompact, locally irreducible conformally K\"ahler shrinkers, leafwise transnormality singles out the FIK shrinker. In particular, the metric is K\"ahler, though not necessarily for the complex structure in \textup{\textbf{(H)}}; see the discussion after Proposition~\ref{prop:kahler}. The FIK shrinker lives on the blow-up of $\C^2$ at the origin, has bounded curvature and is asymptotic to a K\"ahler cone over $\mathbb S^3$. M\'aximo \cite{Maximo} showed that it models the contraction of a $(-1)$-curve in the K\"ahler--Ricci flow. More generally, on a compact K\"ahler surface, every non-collapsed finite-time singularity of this flow is of Type~I \cite{CHM25}, and the corresponding blow-up model is the FIK shrinker \cite{CCD}. Earlier characterizations of the FIK shrinker \cites{CDS,LW26} assume that the metric is K\"ahler; here this is a conclusion, without any assumption on its curvature or asymptotic behavior.
\end{remark}
\begin{remark}\label{rem:sharp}
	Both noncompactness and local irreducibility are needed in Theorem~\ref{thm:main}. 
    %The Gaussian soliton and the products $\mathbb S^2\times\R^2$ and $\mathbb S^3\times\R$ satisfy \textup{\textbf{(H)}} but are reducible. 
    The compact K\"ahler shrinker of Cao--Koiso \cites{Cao1,Ko} on $\CP^2\sharp(-\CP^2)$ satisfies \textup{\textbf{(H)}} and is irreducible, and Corollary \ref{cor:reducible} below lists the reducible shrinkers that satisfy \textup{\textbf{(H)}}. The toric shrinker of \cite{BCCD} is K\"ahler, irreducible and noncompact, so by Theorem~\ref{thm:main} its potential is not leafwise transnormal. We do not know whether the conformally K\"ahler condition can be removed.
\end{remark}

 Removing local irreducibility of Theorem~\ref{thm:main} only rigid examples are added. In this setting, the following classification is proved in Subsection \ref{sec:cor:reducible}.

\begin{corollary}
\label{cor:reducible}
Let $(M^4,\,g,\,f)$ be a complete, noncompact GSRS satisfying \textup{\textbf{(H)}}. Then $(M^4,\,g)$ is isometric to one of the following:

\begin{enumerate}[label=\textup{(\roman*)}]
\item the Feldman--Ilmanen--Knopf shrinker;
\item the Gaussian soliton on $\mathbb R^4$;
\item the product $\mathbb S^2\times\mathbb R^2$;
\item the round cylinder quotient $(\mathbb S^3/\mathcal D)\times\mathbb R$, where $\mathcal D\subset U(2)$ is a finite subgroup acting freely on the unit sphere in $\mathbb C^2$.
\end{enumerate} Every model listed above satisfies \textup{\textbf{(H)}}. In particular, every such Ricci shrinker other than the FIK shrinker has constant scalar curvature. If $M^4$ is simply connected, the only model in \textup{(iv)} is the round cylinder $\mathbb S^3\times\mathbb R$.
\end{corollary}

$U(2)$-invariant metrics provide the standard setting in which four-dimensional Ricci flow singularities with a collapsing two-sphere are constructed and analyzed \cites{Maximo,App23}; a more general setup is investigated in \cites{FT26a,FT26b}. In the simply connected case, hypothesis \textup{\textbf{(H)}} enters the proof of Theorem~\ref{thm:main} only through the construction of a cohomogeneity-one action with Lie
algebra $\mathfrak u(2)$ in Proposition~\ref{prop:global}. It is therefore natural to ask whether one needs to prescribe the acting group. Our next result shows that cohomogeneity one alone suffices.

\begin{maintheorem}\label{thm:U2}
Let $(M^4,\,g,\,f)$ be a complete, noncompact, locally irreducible GSRS. If $M^4$ admits an isometric action of cohomogeneity one, then
$(M^4,\,g)$ is isometric to the FIK shrinker. 
\end{maintheorem}

\begin{remark}
Theorem~\ref{thm:U2} assumes neither a complex structure nor any condition on $f$ beyond the Ricci soliton equation (\ref{eq:soliton}). The main additional case is an $SU(2)$-action with three possibly distinct orbit radii. In Subsection~\ref{ss:U2}, we compare their ratios and use completeness to show that two radii coincide, giving an additional circle of isometries. A posteriori, as in Theorem~\ref{thm:main}, the potential is globally transnormal.

Appleton \cite{App23}*{Theorem~6.1} excluded complete $U(2)$-invariant GSRS of bounded curvature on $\mathcal O(-k)\to\CP^1$, $k\ge2$, under additional inequalities on the warping functions. Here the Ricci soliton equation (\ref{eq:soliton}) and completeness force degree one (see Proposition~\ref{prop:degree}), without a curvature bound.

If local irreducibility is dropped but $M$ is simply connected, Theorem~\ref{thm:U2} and the de Rham argument in the proof of Corollary~\ref{cor:reducible} leave exactly four possibilities, namely
the Gaussian soliton on $\R^4$, the round cylinder $\mathbb S^3\times\R$, the product $\mathbb S^2\times\R^2$ and the FIK shrinker. We also highlight that simple connectivity
is needed for this list. Indeed, the quotient of $\mathbb S^2\times\R^2$ by $(x,v)\mapsto(-x,-v)$ carries a
cohomogeneity-one action of $SO(3)\times SO(2)$ with singular orbit $\mathbb{RP}^2$, and it is
none of the four models.
\end{remark}

\subsection*{Main ideas and organization}
The proof builds on the alignment theorem and the local normal form of \cite{RT}, on standard results for GSRS, and on the spectral gap of the drifted Laplacian. In the steady case, the second and third authors used the first two ingredients to prove Appleton's conjecture \cite{App17} in dimension four. Later and independently, Deng--Wang \cite{DeWa26} and Law \cite{Law26} compared steady trajectories at a common value of the squared Hopf ratio. Written in a suitable clock, the equations for the Hopf ratio and the K\"ahler defect are the same as in the steady case, but the potential derivative has the opposite sign, and the values at the bolt and the behavior at infinity differ; see Section~\ref{sec:clock}. These differences prevent a direct use of the steady comparison argument. Instead, we follow a single trajectory and compare its evolution with fixed thresholds. We first assume that $M^4$ is simply connected; this assumption is removed at the end. 

The proof of Theorem \ref{thm:main} is divided into four steps as follows.

\begin{itemize}

\item[(i)] \emph{Reduction to an ODE} (Section~\ref{sec:reduction}):

Lemma~\ref{lem:orbits} and Propositions~\ref{prop:global}, \ref{prop:Q} and~\ref{prop:untwisted} reduce the problem to a $U(2)$-invariant metric with a twisted bolt $N$ of some degree $m\ge1$. Off the bolt, the metric has the form \eqref{eq:ansatz}, where $t$ is the distance from $N$, and $p$ and $q$ are the warping functions of the fibers and of the base. Moreover, the Hopf ratio $Q=p/q$ increases from zero and stays below one. Lemma~\ref{lem:monotone} shows, by the spectral gap of the drifted Laplacian, that $f$ has no critical points off the bolt.

\item[(ii)] \emph{The mirror defect} (Section~\ref{sec:defect}):

The metric is K\"ahler for the complex structure $J_+$ of Remark~\ref{rem:mirror} exactly when $qq'=p$, and K\"ahler for the opposite complex structure $J_-$ exactly when $qq'=-p$. A Riccati equation for $\vt=qq'/p$ (Lemma~\ref{lem:riccati}) gives $qq'\le p$ (Proposition~\ref{prop:alternative}). Equality holds identically exactly on the K\"ahler branch, which is the FIK shrinker (Proposition~\ref{prop:kahler}). Otherwise the \emph{mirror defect} $qq'+p$ changes sign. Together with the bolt inequality established in Step~(iii), Proposition~\ref{prop:excursion} shows that the set where it is negative is a nonempty, bounded, finite union of intervals. After multiplication by $e^{-f}p$, the mirror defect solves a Sturm--Liouville equation (Lemma~\ref{lem:weighted}). A nontrivial solution cannot vanish at both endpoints of an interval on which the equation admits a positive supersolution (Proposition~\ref{prop:picone}).

\item[(iii)] \emph{Degree one and the bound $B<1$} (Section~\ref{sec:clock}):

As Deng--Wang \cite{DeWa26} do in the steady case, we use the squared Hopf ratio $S=Q^2$, and we compare $B=qQ'/(1-S)$, the quantity $\chi$ of \cite{RT}*{Section~6}, with constant thresholds. At the bolt, we have $B=m$. Lemma~\ref{lem:B} shows that $B$ cannot cross $2$ downwards, while the tail estimate in Lemma~\ref{lem:Btail} forces $B\to0$ along every complete twisted bolt. Hence $m=1$. In degree one, Lemma~\ref{lem:global-B} gives $B<1$ everywhere off the bolt, together with an inequality for the bolt data, which we call the bolt inequality.

\item[(iv)] \emph{Delaying the first zero} (Sections~\ref{sec:weights} and~\ref{sec:combined}):

For a weight that depends only on $S$, the residual in the Picone criterion depends only on $S$, $B$ and $(qq'+p)/p$ (Lemmas~\ref{lem:kappa} and~\ref{lem:residual}). Instead of comparing on every nodal interval, we first locate the first zero of the mirror defect. Using the bolt inequality and completeness, Lemmas~\ref{lem:combined-growth} and~\ref{lem:combined-delay} show that it occurs only after $Q^2$ has passed $7/20$. On the ensuing negative interval, the explicit weight $(3Q^2-1)^{1/3}$ has negative residual (Lemma~\ref{lem:combined-cuberoot}), because $B<1$ there. Hence, by Proposition~\ref{prop:picone}, the first excursion cannot close, which contradicts Step~(ii) unless the Ricci soliton is the FIK shrinker.
\end{itemize}

Corollary \ref{cor:reducible} and Theorem \ref{thm:U2} are proved in Subsections \ref{sec:cor:reducible} and \ref{ss:U2}.
\vspace{0.10cm}

\section{Preliminaries and reduction to an ODE}\label{sec:reduction}
In this section we reduce Theorem~\ref{thm:main} to a problem for a system of ordinary differential equations.
\begin{itemize}
\item Subsections~\ref{ss:identities}--\ref{ss:bolts} set up the $U(2)$-invariant equations and their solutions near a two-dimensional singular orbit.
\item Subsection~\ref{ss:global} shows, using (H) and \cite{RT}, that every soliton in Theorem~\ref{thm:main} is of this form; for Theorem~\ref{thm:U2} we obtain the same symmetry on the universal cover in Subsection~\ref{ss:U2}.
\item Subsections~\ref{ss:endpoint}--\ref{ss:flux} use completeness to exclude every orbit type except a twisted bolt, and record the estimates along the complete ray.
\end{itemize}

\subsection{Shrinking Ricci solitons}\label{ss:identities}
We first recall some Ricci soliton identities and growth estimates used in the geometric reduction.

\begin{lemma}[\cite{Hamilton2}]
\label{lem1}
Let $\big(M^n,\,g,\,f\big)$ be an $n$-dimensional GSRS satisfying \eqref{eq:soliton}. Then we have:
\begin{enumerate}
\item[{\rm (1)}] $R+\Delta f=n/2.$
\vspace{0.30cm}
\item[{\rm (2)}] $\nabla R=2\Ric(\nabla f).$
\vspace{0.30cm}
\item[{\rm (3)}] $\Delta_{f} R= R-2|\Ric|^{2}.$
\vspace{0.30cm}
\item[{\rm (4)}] $R+|\nabla f|^2=f$ (after normalizing).
\vspace{0.30cm}
\item[{\rm (5)}] $\Delta_{f} R_{ij}=R_{ij}-2R_{ikjl}R_{kl}.$
\end{enumerate} Here, $\Delta_f=\Delta-\langle\nabla f,\nabla\cdot\rangle$ stands for the drifted Laplacian.
\end{lemma}

In \cite{Che09}, Chen showed that every complete GSRS has positive scalar curvature unless it is
flat. Cao and Zhou \cite{CZ10}*{Theorem~1.1, Lemma~2.3} proved that $f$ is proper with quadratic growth:
\begin{equation}\label{eq:CZ}
\frac14\bigl(d(x_0,x)-C\bigr)_+^2\ \le\ f(x)\ \le\ \frac14\bigl(d(x_0,x)+C\bigr)^2 .
\end{equation}
They also showed that every complete noncompact GSRS has at most Euclidean volume growth \cite{CZ10}*{Theorem 1.2}. Moreover, these asymptotic estimates are optimal in the sense that they are achieved by the Gaussian shrinker $(\mathbb R^n,\,g=\delta_{ij},\,f(x)=\frac{1}{4}|x|^2).$

On a locally irreducible Ricci shrinker, $f$ is determined up to an additive constant. Indeed, the difference of two potentials has parallel gradient, and a nonzero parallel vector field would split off a line locally. Hence $f\circ\gamma=f$ for every isometry $\gamma$, because $f\circ\gamma$ is again a potential and has the same minimum as $f$. In particular, $f$ is invariant under every compact group of isometries.

\subsection{The \texorpdfstring{$U(2)$}{U(2)}-invariant ansatz and the radial equations}
\label{ss:ansatz}
Let $\big(M^4,\,g,\,f\big)$ be a four-dimensional GSRS satisfying \eqref{eq:soliton}. In Subsection~\ref{ss:global} we will show that the Ricci solitons in Theorem~\ref{thm:main} are $U(2)$-invariant, and here we write down the Ricci soliton equation for such metrics.

Let $h$ be the round metric on $\mathbb S^2$ with Gaussian curvature $K_h=4$, that is, the sphere of radius $1/2$, with area form $\omega_h$ and total area $\pi.$ Over $\mathbb S^2$ we take a principal circle bundle with connection form $\eta,$ and we distinguish two cases.
\begin{itemize}
\item In the \emph{twisted} case ($\varepsilon=1$) the bundle has nonzero degree $m$, and $\eta$ is normalized by $d\eta=2\omega_h$. As $\int_{\mathbb S^2} 2\omega_h =2\pi$, this normalization forces the fiber to have period $2\pi/m$, which is $2\pi$ for the Hopf bundle (see Lemma~\ref{lem:orbits}).
\item In the \emph{untwisted} case ($\varepsilon=0$) the bundle is the product $\mathbb S^2\times\mathbb S^1$, and $\eta=d\theta$.
\end{itemize}
Thus $d\eta=2\varepsilon\,\omega_h$ in both cases, and the single parameter $\varepsilon$ records the twisting. We consider metrics
\begin{equation}\label{eq:ansatz}
g=dt^2+p(t)^2\eta^2+q(t)^2h
\end{equation}
with radial potential $f=f(t),$ where $t$ is arclength along the geodesics orthogonal to the orbits. The warping functions have a direct geometric meaning. The sphere of $q^2h$ has radius $q/2,$ and a fiber has length $2\pi p /m.$

The normalization $K_h=4$ is chosen so that the model cases take their familiar form. For $\varepsilon=1$ and $p=q=1$, the metric $\eta^2+h$ is the round metric on the total space of the bundle, namely, the unit three-sphere for the Hopf bundle and the lens space $\mathbb S^3/\mathbb Z_m$ in degree $m$. Accordingly, $p=q=t$ gives the flat metric on $\R^4$ in the Hopf case. Now, we set
\begin{equation*}
F=f',\,\, x=\frac{p'}p,\,\, y=\frac{q'}q,\,\, z=\frac p{q^2},\,\, Q=\frac pq,\,\, H=x+2y,\,\, D=x^2+2y^2,\,\, A=F-H.
\end{equation*}
Here $x$ and $y$ are the principal curvatures of the orbits, $H$ is their mean curvature, and $Q$ is the \emph{Hopf ratio}.

Let $e_0=\partial_t$, let $e_1$ be the unit vertical field, and let $e_2,e_3$ be horizontal and orthonormal. A straightforward computation (see \cite{App23}*{Section~2}; compare \cite{RT}*{Eq. (4.1)}) shows that the Ricci tensor of \eqref{eq:ansatz} is diagonal in this frame, with
\begin{align*}
\Ric(e_0,e_0)&=-\frac{p''}p-2\frac{q''}q,\\
\Ric(e_1,e_1)&=-\frac{p''}p-2\frac{p'q'}{pq}+2\varepsilon\frac{p^2}{q^4},\\
\Ric(e_2,e_2)&=\Ric(e_3,e_3)=-\frac{q''}q-\frac{p'q'}{pq}-\frac{(q')^2}{q^2}+\frac4{q^2}-2\varepsilon\frac{p^2}{q^4}.
\end{align*} The Hessian of a radial function is also diagonal, with entries $f''$, $Fx$, $Fy$, $Fy$. Therefore \eqref{eq:soliton} for \eqref{eq:ansatz} is equivalent to the system
\begin{align}
p''&=(F-2y)p'+2\varepsilon\frac{p^3}{q^4}-\frac p2,\label{eq:p}\\
q''&=(F-x)q'-\frac{(q')^2}q+\frac4q-2\varepsilon\frac{p^2}{q^3}-\frac q2,\label{eq:q}\\
F'&=\frac12+\frac{p''}p+2\frac{q''}q.\label{eq:F}
\end{align}
Each of these is one of the three equations $\Ric(e_i,e_i)+\Hess f(e_i,e_i)=\frac12$, solved for the second derivative.

On the principal part $\{p,q>0\}$ it is convenient to use the logarithmic derivatives. Since $x'=p''/p-x^2$ and $y'=q''/q-y^2$, the system \eqref{eq:p}--\eqref{eq:F} reads
\begin{equation}\label{eq:xyA}
x'=Ax+2\varepsilon z^2-\frac12,\qquad y'=Ay+\frac4{q^2}-2\varepsilon z^2-\frac12,
\qquad A'=\frac12+D,
\end{equation}
together with
\[
p'=xp,\quad q'=yq\quad \hbox{and}\quad F=A+x+2y.
\]
For the last equation, \eqref{eq:F} gives
\[
F'=\frac12+(x'+x^2)+2(y'+y^2),
\]
so that
\[
A'=F'-x'-2y'=\frac12+D.
\]

Finally, $\Delta f=f''+Hf'$ for a radial function. Combining (1) and (4) of Lemma~\ref{lem1}, one deduces that
\begin{equation}\label{eq:scalar}
f''+Hf'-(f')^2+f=2 .
\end{equation}

\begin{remark}\label{rem:mirror}
The ansatz carries two natural complex structures, and for each of them the K\"ahler condition is a first-order relation between $p$ and $q$. Let $\varepsilon=1$, and let $J_+$ be the almost complex structure with $J_+e_0=e_1$ that acts on the horizontal plane as the complex structure of $(\mathbb S^2,h)$. By \cite{RT}*{Subsection~7.1}, $J_+$ is integrable, and its fundamental form $$\omega=p\,dt\wedge\eta+q^2\omega_h$$ satisfies $d\omega=2(qq'-p)\,dt\wedge\omega_h$. Hence $g$ is K\"ahler for $J_+$ exactly when $qq'=p$, and $e^{2v}g$ is K\"ahler for $J_+$ on the whole principal part exactly when $v'=p/q^2-q'/q$ \cite{RT}*{Eq. (7.1)}. Reversing the orientation of the fibers, that is, replacing $e_1$ by $-e_1$, gives a second structure $J_-$, for which the same holds with $-p$ in place of $p$. In particular, $g$ is conformally K\"ahler for both structures.

The two structures are exchanged by the mirror map $(p,q,F)\mapsto(-p,q,F),$ which leaves the system \eqref{eq:p}--\eqref{eq:F} invariant and interchanges the conditions $qq'=\pm p$. Moreover, the metric depends on $p$ only through $p^2$, so the mirror map produces no new metric; it describes the same metric with the opposite fiber orientation. No other invariant structures occur. At a principal point the isotropy group rotates the horizontal plane, and among the vectors orthogonal to $e_0$ it fixes only the multiples of $e_1$. An invariant compatible almost complex structure therefore maps $e_0$ to $\pm e_1$ and acts on the horizontal plane by $\pm$ its rotation. Up to replacing a structure by its negative, this leaves exactly $J_+$ and $J_-$.
\end{remark}

%Table~\ref{tab:notation} collects the symbols used throughout, with the place where each is introduced.
%\begin{table}[ht]
%\centering\small
%\caption{Main notation.}\label{tab:notation}
%\begin{tabular}{lll}
%\toprule
%symbol & meaning & introduced\\ \midrule $t$; $p,q$ & distance to $N$; warping functions in \eqref{eq:ansatz} & \S\ref{ss:ansatz}\\
%$F$; $x,y,z$ & $f'$; $p'/p$, $q'/q$, $p/q^2$ & \S\ref{ss:ansatz}\\
%$H$, $D$, $A$ & $x+2y$, $x^2+2y^2$, $F-H$ & \S\ref{ss:ansatz}\\
%$m$; $r,\mu$ & bolt degree; bolt data \eqref{eq:bolt} & \S\ref{ss:bolts}\\
%$Q$, $S$ & Hopf ratio $p/q$, its square & \S\ref{ss:ansatz}, \S\ref{ss:bolts}\\
%$\vt$, $w$; $\cE$ & $qq'/p$, $\vt+1$; $\{w<0\}$ & \S\ref{ss:bolts}\\
%$c$; $\sigma$, $\Phi$ & $F/p$; $e^{-f}p^3q^2$, $\sigma c'$ & \S\ref{ss:flux}, \S\ref{ss:defect}\\
%$P$, $\nu$, $B$ & $p'$, $qQ'=P-Qq'$, $\nu/(1-S)$ & \S\ref{ss:bolts}, \S\ref{ss:SL}, \S\ref{sec:clock}\\
%$\Gamma$, $\Lambda$ & transported defect and its coefficient & \S\ref{ss:SL}\\
%$\cZ$, $\rho$ & $e^{-f}p(qq'+p)$, $e^f/(pq^2)$ & \S\ref{ss:SL}\\
%$\mathfrak L$ & the Picone operator & Prop.~\ref{prop:picone}\\
%$K$, $L$; $V$ & $Fq^2/(2p)$, $q^2/2$; $K-\vt$ & \S\ref{ss:clock}\\
%$\tau$ & clock time, $d\tau=z\,dt$ & \S\ref{ss:clock}\\
%$\kappa$, $\Omega_\kappa$; $k_i$, $\gamma_i$ & $d\log h/dS$, residual; its coefficients & \S\ref{ss:kappa}\\
%\bottomrule
%\end{tabular}
%\end{table}

\subsection{Bolts and the singular initial value problem}\label{ss:bolts}
A \emph{bolt} is a two-dimensional singular orbit at $t=0$. Smoothness at a bolt of degree $m\ge1$ means that $p$ extends to an odd function of $t$ and $q$, $f$ extend to even functions, with
\begin{equation}\label{eq:bolt}
p(0)=0,\ \ p'(0)=m,\ \ q(0)=r>0,\ \ q'(0)=0,\ \ f'(0)=0,\ \ f''(0)=\mu.
\end{equation}
Here $p(0)=q'(0)=f'(0)=0$ follow from the parity conditions, and $\mu$ is simply the value of $f''$ at the bolt. The condition $p'(0)=m$ reflects the fiber period. A fiber has length $2\pi p/m$, so near the bolt it is a circle of radius $t$, as smoothness requires. The free data are therefore the pair $(r,\mu)$, and each pair determines a unique germ of solution \cite{Don25}.

As $t$ is the distance to $N$, a bolt solution defines a complete noncompact manifold with orbit space $[0,\infty)$ exactly when it exists for all $t\ge0$ with $p,q>0$ for $t>0$. Otherwise the maximal interval is finite, and the solution either becomes singular, which contradicts completeness, or closes up at a second singular orbit, which makes $M$ compact. Neither can happen here.

On the principal part put
\[
S=Q^2,\qquad P=p',\qquad \vt=\frac{qq'}p,\qquad w=\vt+1 .
\]
By Remark~\ref{rem:mirror}, $\vt-1$ and $w$ measure the failure of the two K\"ahler conditions:
\[
qq'-p=p(\vt-1)\quad\hbox{and}\quad qq'+p=pw.
\]
We call $qq'+p$ the \emph{mirror defect} and put
\[
\cE=\{w<0\}=\{qq'+p<0\}.
\]
An \emph{excursion} is a component of $\cE$. A downward zero of $w$ at positive time is an \emph{entry}, and an upward one is an \emph{exit}.

\subsection{Alignment and the global action}\label{ss:global}
In this subsection, we shall show that every simply connected soliton in Theorem~\ref{thm:main} is $U(2)$-invariant. The assumption of simple connectivity will be removed at the end of the proof of Theorem~\ref{thm:main}. We first describe the orbits of the relevant group actions. Apart from the last assertion of Lemma \ref{lem:orbits}, this part uses neither the Ricci soliton equation nor a complex structure, and it is also used in the proof of Theorem~\ref{thm:U2}.

\begin{lemma}\label{lem:orbits}
Let $(M^4,g)$ be complete, noncompact and simply connected, and let a compact connected Lie group $G$ with Lie algebra $\mathfrak u(2)$ act on $M$ isometrically, effectively and with cohomogeneity one. Then the orbit space is $\R$ or $[0,\infty)$.
\begin{enumerate}[label=\textup{(\roman*)}]
\item If the orbit space is $\R$, the principal orbit is $\mathbb S^3$.
\item If it is $[0,\infty)$, the singular orbit is a fixed point, called a \emph{nut}, or a round, totally geodesic two-sphere $N$, and $M$ is its normal bundle.
\end{enumerate}
On the principal part the metric has the form \eqref{eq:ansatz}. The line and the nut have $\varepsilon=1$; at a nut $p=t+O(t^3)$ and $q=t+O(t^3)$. At a bolt, if the normal Euler number is nonzero, then $\varepsilon=1$ and $m$ is its absolute value; if it is zero, then $\varepsilon=0$, $m=1$, $\eta=d\theta$ and $M\cong\mathbb S^2\times\R^2$. If, moreover, $g$ is a nonflat GSRS with nonconstant $G$-invariant potential $f$, then at a bolt \eqref{eq:bolt} holds with $\mu\neq0$ and $\mu<1$.
\end{lemma}

\begin{proof}
By the slice theorem \cite{Don25}*{Section~2}, $M/G$ is a connected one-dimensional manifold, possibly with boundary, so it is $\R$, $[0,\infty)$, $\mathbb S^1$ or $[0,1]$. The last two are compact and would make $M$ compact. So $M/G$ is $\R$ or $[0,\infty)$.

The identity component of a principal isotropy group is a circle, and it is not central in $G$. Indeed, the identity component of the center of $G$ is normal, so if it fixed a point of a principal orbit, it would fix every principal orbit pointwise and hence act trivially on $M$, contrary to effectiveness. This circle lies in a maximal torus, and since the roots of $G$ vanish exactly on the Lie algebra of the center, it acts on the tangent space of a principal orbit trivially on a line and by nontrivial rotations on the orthogonal plane. The line is spanned by the Killing field $\xi$ that generates the identity component $Z$ of the center of $G$, a circle that meets each principal isotropy group in a finite group. Therefore, the orbits of $Z$ are the fibers of a circle bundle over a homogeneous surface, and the one-form that equals $1$ on $\xi$ and vanishes on the orthogonal plane is a connection form $\eta$. Hence every $G$-invariant metric on a principal orbit has the form $p^2\eta^2+q^2h$, with $\eta=d\theta$ if the circle bundle is trivial, and $g$ has the form \eqref{eq:ansatz} on the principal part.

Suppose first that the orbit space is $\R$. Then $M\cong\R\times\mathcal P$ for a compact, connected principal orbit $\mathcal P$, and $\mathcal P$ is simply connected because $M$ is. The $SU(2)$ factor of $G$ acts transitively on $\mathcal P$. Indeed, it is normal in $G$, and $G$ is transitive on $\mathcal P$, so all its orbits in $\mathcal P$ have the same dimension. Zero-dimensional orbits would make the circle $G/SU(2)$ act transitively on $\mathcal P$, which is impossible, as $dim\,\mathcal P =3,$ and one-dimensional orbits do not occur, because $SU(2)$ has no two-dimensional closed subgroups. If the orbits of the connected subgroup with Lie algebra $\mathfrak{su}(2)$ were two-dimensional, their quotient in $\mathcal P$ would be a circle. The fibers are connected, so the homotopy exact sequence gives a surjection $\pi_1(\mathcal P)\twoheadrightarrow\pi_1(\mathbb S^1)\cong\mathbb Z$, contrary to the simple connectivity of $\mathcal P$. Thus $\mathcal P$ is a quotient of $SU(2)$ by a finite subgroup, and simple connectivity gives $\mathcal P=\mathbb S^3$. In particular, the metric has the form \eqref{eq:ansatz} with $\varepsilon=1$ and $p,q>0$.

Suppose now that the orbit space is $[0,\infty)$, and let $N$ be the boundary orbit, of codimension $d$. Then $M$ is diffeomorphic to the normal bundle of $N$, and $N$ is compact, connected and simply connected. Two values of $d$ are impossible.
\begin{itemize}
\item If $d=1$, the principal orbits near $N$ are the unit normal bundles of $N$ at small radius, each a two-sheeted covering of $N$. As $N$ is simply connected, the normal line bundle is trivial and this covering is disconnected. But principal orbits are connected, because $G$ is connected.
\item If $d=3$, then $N$ is a compact connected curve, that is, a circle, which is not simply connected.
\end{itemize}
The two remaining values give the nut and the bolt.
\begin{itemize}
\item If $d=4$, the orbit $N$ is a fixed point. As the action is effective, the isotropy representation at $N$ is faithful, and its image is a four-dimensional connected closed subgroup of $SO(4)$, hence conjugate to $U(2)$ after possibly reversing the orientation. So the action near $N$ is the standard $U(2)$-action at a smooth nut; compare \cite{RT}*{Subsection~4.3}.
\item If $d=2$, the isotropy group is two-dimensional and connected, hence a maximal torus, and it contains the center of $G$. So a central circle fixes $N$ pointwise. It acts trivially on the tangent plane of $N$ and, since the action is effective, by nontrivial rotations on the normal plane. As a component of the fixed set of a group of isometries, $N$ is totally geodesic. Finally, $N=SU(2)/U(1)$ is a simply connected homogeneous surface, hence a round two-sphere.
\end{itemize}
The bundle normalization is that of \cite{RT}*{Subsection~4.4}. With fiber period $2\pi$ and $K_h=4$, the curvature is $2e\,\omega_h$, where $e$ is the normal Euler number. For $e\ne0$ we orient the fiber so that the curvature is positive and divide the connection by $m=|e|$. This gives $d\eta=2\omega_h$ and fiber period $2\pi/m$, and it rescales $p$ by $m$, so that $p'(0)=m$. For $e=0$ the connection is gauge equivalent to $d\theta$, because $H^1(\mathbb S^2;\R)=0$.

It remains to prove the statements about $f$. At a singular orbit of codimension $d$, analyticity gives $f=f_*+a_jt^{2j}+\cdots$ with $a_j\ne0$, and $H=(d-1)/t+O(1)$. If $j>1$, the term $2j(2j+d-2)a_jt^{2j-2}$ in \eqref{eq:scalar} cannot be balanced, so $j=1$. At a bolt this gives $\mu=f''(0)=2a_1\neq0$.

At the bolt, $\Hess f$ vanishes in the tangential directions and equals $\mu\,\mathrm{Id}$ in the normal ones. So $R|_N=2-2\mu$ by Lemma~\ref{lem1}\,(1), and $R|_N>0$ by Subsection~\ref{ss:identities}, as $g$ is not flat. Hence $\mu<1$.
\end{proof}

Throughout the rest of this subsection, $(M^4,g,f)$ is a complete, noncompact, simply connected, locally irreducible GSRS satisfying \textup{\textbf{(H)}}.

Hypothesis \textup{\textbf{(H)}} is the leafwise transnormal condition of \cite{RT}, so \cite{RT}*{Theorem~1.2} gives $W_g\equiv0$ or $du\wedge df\equiv0$. As mentioned in the Introduction, a simply connected, complete, conformally flat Ricci shrinker is either a sphere, the Gaussian soliton or a round cylinder (cf. \cite{Zha09}*{Theorem~1.2}), and noncompactness and irreducibility exclude these. Consequently, we have
\begin{equation}\label{eq:aligned}
du\wedge df=0\quad\text{on }M .
\end{equation}
Thus, Proposition~3.3 of \cite{RT} provides, on each regular foliation chart, a coordinate $s=s(f)$ in which the K\"ahler metric $k=e^{2u}g$ reads
\[
k=\frac{ds^2}{\Theta(s)}+\Theta(s)\eta^2+(c_0s+d_0)h_\varkappa,\qquad d\eta=c_0\,\omega_{h_\varkappa}.
\]
Here $\Theta>0$, $c_0s+d_0>0$ and $h_\varkappa$ has constant Gaussian curvature $\varkappa$. The same proposition provides a four-dimensional local Killing algebra preserving $g,f,u,J$ and spanning the tangent spaces of the regular levels of $f$.

The next proposition shows that this local symmetry extends to a global co\-ho\-mo\-ge\-neity-one action, to which Lemma~\ref{lem:orbits} applies.

\begin{proposition}\label{prop:global}
There is a compact connected group $G$ with Lie algebra $\mathfrak u(2)$ that acts on $M$ isometrically, effectively and with cohomogeneity one, and preserves $f$, $u$ and $J$. In particular, the conclusions of Lemma~\ref{lem:orbits} hold, and at a bolt the singular orbit $N$ is $J$-complex.
\end{proposition}

\begin{proof}
The metric $g$ is real analytic, as is every Ricci soliton, and $M$ is simply connected. By Nomizu's theorem, the local Killing fields extend to global complete Killing fields that preserve $f$, $u$ and $J$, and the closure $G$, in the isometry group, of the connected group that they generate acts with cohomogeneity one. This is \cite{RT}*{Subsection~4.1}, whose argument does not use the sign of the soliton constant. In short, such a field $X$ satisfies $Xf=0$ by Subsection~\ref{ss:identities}, hence $Xu=0$ by \eqref{eq:aligned} and density of the regular set. So $X$ is Killing for $k=e^{2u}g$, and $\mathcal L_XJ$, which is $k$-parallel and vanishes on the original chart, vanishes identically. At a regular point the isotropy group fixes $\nabla f$ and $J\nabla f$ and acts faithfully on the orthogonal complex line, so it has dimension at most one. As the orbits lie in the level sets of $f$, this gives $\dim G\le4$, so the closure adds no dimension. As a closed subgroup of the isometry group, $G$ acts effectively.

By \eqref{eq:CZ}, $f$ is proper, so its level sets are compact and $G$-invariant. The isometry group acts properly by the Myers--Steenrod theorem \cite{MySt}, so the isometries that map a given level set of $f$ to itself form a compact set. As $G$ is closed and preserves the level sets of $f$, it is compact.

The local algebra has a central vertical line, with quotient the isometry algebra of $h_\varkappa$, and a quotient of a compact Lie algebra is compact. For $\varkappa<0$ this quotient would be $\mathfrak{sl}_2(\R)$, and for $\varkappa=0$ the Euclidean motion algebra, neither of which is compact. Hence $\varkappa>0$ and $\mathfrak g\cong\mathfrak{su}(2)\oplus\R\cong\mathfrak u(2)$, so Lemma~\ref{lem:orbits} applies. Finally, at a bolt the central circle that fixes $N$ pointwise commutes with $J$, so the tangent and normal planes of $N$ are $J$-invariant, and $N$ is $J$-complex; compare \cite{RT}*{Subsection~4.3}.
\end{proof}

\subsection{Endpoint estimates along a complete ray}\label{ss:endpoint}
In this subsection $(M^4,g,f)$ is a complete Ricci shrinker of the form \eqref{eq:ansatz} under consideration, and a \emph{complete principal ray} is the restriction of its radial solution to a half-line $[T_0,\infty)$ on which $p,q>0$. We note that existence on a half-line alone is not sufficient. Indeed, the estimates below use the completeness of $M$ through \eqref{eq:CZ}. Since $t$ is the distance to a fixed orbit, \eqref{eq:CZ} gives
\[
\frac14(t-C)^2\leq f(t)\le\frac14(t+C)^2.
\]
Since $F^2=f-R\le f$, one deduces that
\begin{equation}\label{eq:CZray}
|F(t)|\le\frac t2+C,\qquad f(t)\ge\frac14(t-C)^2\qquad(t\text{ sufficiently large}).
\end{equation}

Our next three lemmas show that the squared principal curvatures are integrable along a complete principal ray, that multiplication by $e^{-f}$ makes the polynomial expressions specified in Lemma~\ref{lem:gauss} integrable and forces them to vanish at infinity, and that, when $0<Q<1,$ the base radius stays bounded below.

\begin{lemma}\label{lem:shape}
On every complete principal ray, we have
\[
\int_T^\infty D\,dt<\infty,\qquad |\log p|+|\log q|=O(\sqrt t),\qquad A=\frac t2+O(1).
\]
\end{lemma}
\begin{proof}
Set $v=A-t/2-C$, with $C$ as in \eqref{eq:CZray}. By \eqref{eq:xyA}, $v'=D\ge0$. Suppose $v(t_0)>0$. Wherever $v>0$ we get
\[
H=F-A\le\frac t2+C-A=-v<0.
\]
By Cauchy--Schwarz, one sees that
\[
H^2=(x+2y)^2\le3(x^2+2y^2)=3D,
\]
so that
\[
v'=D\ge\frac{H^2}3\ge\frac{v^2}3 .
\]
Thus $v$ stays positive after $t_0$ and $1/v$ decreases at least at rate $1/3$, and consequently, $v$ blows up before $t_0+3/v(t_0)$. This contradicts the existence of the ray on $[T_0,\infty)$. Hence $v\le0$.

Since $v$ is nondecreasing and bounded above by $0$, one obtains that
\[
\int_T^tD=v(t)-v(T)\le-v(T),
\]
which proves the first claim. By Cauchy--Schwarz, one deduces that
\[
|\log p(t)-\log p(T)|\le\int_T^t|x|\le\sqrt{t-T}\,\left(\int_T^tD \right)^{1/2},
\]
and similarly for $q$; this gives the second claim.

In conclusion, integrating $A'=\frac12+D$ yields
\[
A(t)=A(T)+\frac{t-T}2+\int_T^tD,
\]
which is $\frac t2+O(1)$.
\end{proof}

The next estimate justifies the integrations by parts at infinity used below.

\begin{lemma}
\label{lem:gauss}
On a complete principal ray, we have
\[
|x|+|y|+|x'|+|y'|\le Ce^{C\sqrt t}.
\]
Every fixed polynomial expression in $t,F,F',x,y,x',y',p^{\pm1},q^{\pm1}$ grows at most like $Ce^{C\sqrt t}$. Moreover, its product with $e^{-f}$ tends to zero and is absolutely integrable.
\end{lemma}
\begin{proof}
Write the first two equations of \eqref{eq:xyA} as
\[
i'=Ai+\beta_i\quad \hbox{for}\quad i\in\{x,y\},
\]
with
\[
\beta_x=2\varepsilon z^2-\frac12\quad \hbox{and}\quad \beta_y=4q^{-2}-2\varepsilon z^2-\frac12.
\]
By Lemma~\ref{lem:shape}, $p^{\pm1}$ and $q^{\pm1}$ are $O(e^{C\sqrt t})$, and hence, $|\beta_i|\le Ce^{C\sqrt t}$.

Put $I(t)=\int_T^tA$, so that $I(t)\ge t^2/4-Ct$. From this, it follows that
\[
(e^{-I}i)'=e^{-I}\beta_i
\]
is integrable, and hence, $e^{-I}i$ has a limit at infinity. A nonzero limit would give $|i|\ge ce^{I}$ for large $t$, contradicting $\int^\infty i^2\le\int^\infty D<\infty$. Therefore the limit is zero, and
\begin{equation}\label{eq:backward}
i(t)=-\int_t^\infty \mathcal K(t,s)\,\beta_i(s)\,ds,\qquad \mathcal K(t,s)=e^{-\int_t^sA} .
\end{equation}
For $s\ge t,$ we have
\[
\int_t^sA\ge(t/2-C)(s-t)
\]
and
\[
\sqrt s\le\sqrt t+\frac{(s-t)}{(2\sqrt t)}.
\]
Plugging these into \eqref{eq:backward} gives
\[
|i|\le \frac{Ce^{C\sqrt t}}{t}.
\]
The equations \eqref{eq:xyA} then bound $x'$ and $y'$, and \eqref{eq:F} bounds $F'$. Thus, every polynomial in the listed quantities is $O(e^{C\sqrt t})$, while $e^{-f}\le e^{-(t-C)^2/4}$ by \eqref{eq:CZray}.
\end{proof}

Under $0<Q<1,$ the preceding estimates also prevent collapse of the base radius and yield bounded curvature on the tail.

\begin{lemma}
\label{lem:tail-reg}
Let $\varepsilon=1$, and assume $0<Q<1$ on the tail of a complete principal ray. Then there are $q_0,C,T>0$ such that for $t\ge T$
\[
q\ge q_0,\qquad |x|+|y|\le\frac Ct,\qquad x,y\le\frac1{t-C},\qquad p+q\le Ct,\qquad |p'|+|q'|\le C .
\]
In particular, the curvature and $q'$ are bounded on the tail.
\end{lemma}
\begin{proof}
By Lemma~\ref{lem:shape}, $A(s)=s/2+O(1)$, so we may fix constants $C_0\ge0$ and $T_0\ge1$ with
\begin{equation}\label{eq:A-two-sided}
\frac s2-C_0\le A(s)\le\frac s2+C_0\qquad(s\ge T_0).
\end{equation} For $t\le\sigma\le s$, \eqref{eq:A-two-sided} gives $A(\sigma)\ge\sigma/2-C_0\ge t/2-C_0$. Integrating over $[t,s]$,
\[
\int_t^sA\ \ge\ \Bigl(\frac t2-C_0\Bigr)(s-t).
\]
By the previous bound, $\mathcal K(t,s)\le e^{-(t/2-C_0)(s-t)}$. As $t/2-C_0>0$, the substitution $v=s-t$ gives
\[
\int_t^\infty\mathcal K(t,s)\,ds\ \le\ \int_0^\infty e^{-(t/2-C_0)v}\,dv\ =\ \frac1{t/2-C_0}.
\]
Let $t\le s\le t+1/t$. For $\sigma\in[t,s]$, \eqref{eq:A-two-sided} and $1/t\le1$ give
\[
A(\sigma)\le\frac\sigma2+C_0\le\frac{t+1/t}2+C_0\le\frac{t+1}2+C_0 .
\]
The interval $[t,s]$ has length at most $1/t$, so
\begin{eqnarray*}
\int_t^sA\ \le\ \frac1t\Bigl(\frac{t+1}2+C_0\Bigr)=\frac12+\frac1{2t}+\frac{C_0}t\ \le\ 1+C_0\ \le\ 1+2C_0 ,
\end{eqnarray*}
where we used $t\ge1$. Hence
\[
\mathcal K(t,s)\ \ge\ c_0:=e^{-1-2C_0}\qquad(t\le s\le t+1/t).
\]
By Lemma~\ref{lem:shape} and Cauchy--Schwarz, one obtains that
\[
|\log q(s)-\log q(t)|\le t^{-1/2}\left(\int_{T_0}^\infty D\right)^{1/2}
\]
on $[t,t+1/t]$, so $\frac12q(t)\le q(s)\le2q(t)$ there for large $t$.

Since $z^2=Q^2/q^2$, the source for $y$ is
\[
\beta_y=\frac{(4-2Q^2)}{q^2}-\frac12,
\]
and \eqref{eq:backward} reads
\[
y(t)=\int_t^\infty \mathcal K(t,s)\left(\frac12-\frac{4-2Q(s)^2}{q(s)^2}\right)\,ds .
\]
The first term contributes at most $\frac12\int_t^\infty\mathcal K\le2/t$ for large $t$. In the second,
\[
4-2Q^2>2\quad\hbox{and}\quad q(s)\le2q(t)\quad\hbox{on}\quad [t,t+1/t],
\]
so that interval alone contributes at least $c_0\cdot\frac{2}{4q(t)^2}\cdot\frac1t$. Thus
\[
y(t)\le\frac2t-\frac{c_1}{t\,q(t)^2},\quad\hbox{where}\quad c_1=\frac{c_0}2 .
\]
Put $q_0=\sqrt{c_1}/2$. If $q(t_1)\le q_0$ at some large $t_1$, then, as long as $q\le q_0$, we have
\[
(q^2)'=2q^2y\le\frac{4q^2-2c_1}t\le-\frac{c_1}t .
\]
So $q^2$ keeps decreasing and, since $\int^\infty dt/t=\infty$, would reach zero at a finite time, which is impossible. Therefore $q>q_0$ for large $t$.

Now $z=Q/q<1/q_0$, so the sources in \eqref{eq:backward} are bounded, and
\[
|x|+|y|\le C\int_t^\infty\mathcal K\le \frac{C}{t}.
\]
Moreover, $\beta_x+\frac12\ge0$ and $\beta_y+\frac12\ge0$, so \eqref{eq:backward} gives
\[
x,y\le\frac12\int_t^\infty \mathcal K\,ds\le \frac{1}{t-2C_0}.
\]
Integrating $(\log p)'=x$ and $(\log q)'=y$ gives $p,q\le Ct$, hence $|p'|=|x|p\le C$ and $|q'|\le C$, and \eqref{eq:xyA} bounds $x',y'$. In an orthonormal frame, the curvature of \eqref{eq:ansatz} is polynomial in $x,y,x',y',z,z'=(x-2y)z$ and $q^{-1}$, all of which are bounded. This finishes the proof.
\end{proof}

\subsection{The Hopf ratio}\label{ss:hopf}
For $\varepsilon=1$, the Hopf ratio satisfies
\begin{equation}
\label{eq:Q2l}
Q''=(F-3y)Q'+\frac{4Q(Q^2-1)}{q^2},
\end{equation}
which is \cite{RT}*{Eq. (5.3)}; the soliton constant does not enter. Indeed, it cancels when the first two equations in \eqref{eq:xyA} are subtracted, which gives $$(x-y)'=A(x-y)+4z^2-4/q^2,$$ and $Q'=Q(x-y)$ and $A+x-y=F-3y$ then give the stated equation. With $\varpi=e^{-f}q^3$, so that $\varpi'/\varpi=3y-F$, it reads
\begin{equation}\label{eq:Qeq}
(\varpi Q')'=4e^{-f}qQ(Q^2-1).
\end{equation}
Multiplying \eqref{eq:Qeq} by $Q-1$ and integrating by parts gives, for $a<b$,
\begin{equation}\label{eq:Qenergy}
\bigl[\varpi Q'(Q-1)\bigr]_a^b=\int_a^b\varpi(Q')^2\,dt+4\int_a^be^{-f}qQ(Q+1)(Q-1)^2\,dt .
\end{equation}
Both integrands on the right hand side are nonnegative.

We are going to use (\ref{eq:Qenergy}) to exclude the line and the nut, and to show that along a twisted bolt the Hopf ratio increases from zero and stays below one.

\begin{proposition}\label{prop:Q}
In the situation of Lemma~\ref{lem:orbits}, let $g$ be a locally irreducible GSRS with $G$-invariant potential. Then the orbit space is not a line and the singular orbit is not a nut. On every complete twisted bolt,
\begin{equation}\label{eq:Q-bounds}
0<Q<1,\qquad Q'>0\qquad(t>0).
\end{equation}
\end{proposition}
\begin{proof}
On a line, both ends of the orbit space are complete rays, and the boundary terms in \eqref{eq:Qenergy} vanish at both ends by Lemma~\ref{lem:gauss}. At a nut, we have
\[
p=t+O(t^3)\quad \hbox{and}\quad q=t+O(t^3).
\]
Thereby, $Q-1=O(t^2)$, $Q'=O(t)$ and $\varpi=O(t^3)$, and the boundary term vanishes at $t=0$ as well. In both cases the right side of \eqref{eq:Qenergy} over the whole orbit space is zero, and therefore, $Q\equiv1$. From this, it follows that $p=q$ and
\[
g=dt^2+q^2(\eta^2+h)
\]
is a warped product over the round three-sphere, hence locally conformally flat. By \cite{Zha09}, $(M^4,\,g)$ is the Gaussian space $\R^4$ or the round cylinder $\mathbb S^3\times\R$, and both are reducible. This contradicts irreducibility.

Consider now a twisted bolt, where $Q(0)=0$. Multiply \eqref{eq:Qeq} by $(Q-1)_+$ and integrate over $[0,\infty)$. The boundary terms vanish, at $t=0$ because $(Q-1)_+=0$ there, and at infinity by Lemma~\ref{lem:gauss}. This gives
\[
-\int_{\{Q>1\}}\varpi(Q')^2\,dt=4\int_{\{Q>1\}}e^{-f}qQ(Q+1)(Q-1)^2\,dt ,
\]
so both sides vanish, and $Q\le1$. Integrating \eqref{eq:Qeq} from $t$ to infinity, again with Lemma~\ref{lem:gauss}, gives
\[
\varpi Q'(t)=4\int_t^\infty e^{-f}qQ(1-Q^2)\,ds\ \ge0 .
\]
If $Q(t_0)=1$ for some $t_0>0$, then $Q\equiv1$ on $[t_0,\infty)$ by monotonicity, hence everywhere by analyticity of the Ricci soliton, contradicting $Q(0)=0$. Therefore $Q<1$ for $t>0$, the integrand above is positive, and $Q'>0$. Finally $Q>0$ for $t>0$ since $p,q>0$.
\end{proof}

\subsection{The potential flux and the untwisted bolt}\label{ss:flux}
The remaining case to exclude is the untwisted bolt. For this we use $c=F/p$, whose equation is linear, homogeneous and in divergence form, with a flux that vanishes at both ends.

\begin{lemma}\label{lem:flux}
On a complete bolt branch, set $c=F/p$ and $\sigma=e^{-f}p^3q^2$. Then
\begin{equation}\label{eq:flux}
(\sigma c')'=2\sigma(y^2-\varepsilon z^2)c=2e^{-f}p^2F\bigl((q')^2-\varepsilon Q^2\bigr),
\end{equation}
and $\sigma c'$ vanishes at $t=0$ and as $t\to\infty$. Therefore
\[
\int_0^\infty e^{-f}p^2F\left((q')^2-\varepsilon Q^2\right)\,dt=0.
\]
\end{lemma}
\begin{proof}
Differentiating \eqref{eq:scalar} gives $$F''+H'F+HF'-2FF'+F=0,$$ and \eqref{eq:xyA} yields $$H'=F'-A'=F'-\frac12-D.$$ Hence
\[
F''-AF'+\left(\frac12-D\right)F=0 ,
\]
which is the shrinking analogue of the last identity in \cite{RT}*{Eq. (4.2)}. Substitute $F=pc,$ divide by $p$, and then use \eqref{eq:xyA} and the fact that
\[
\frac{p''}{p}=x'+x^2=Ax+2\varepsilon z^2-\frac12+x^2
\]
in order to infer that the terms without derivatives of $c$ add up to
\begin{equation*}
c\left(Ax+2\varepsilon z^2-\frac12+x^2-Ax+\frac12-x^2-2y^2\right)=2\left(\varepsilon z^2-y^2\right)\,c .
\end{equation*}

Note that the terms with $c'$ are $2x\,c'-A\,c'$. Thus, one concludes that
\[
c''+(2x-A)c'=2(y^2-\varepsilon z^2)c\quad \hbox{with}\quad 2x-A=3x+2y-F=\sigma'/\sigma.
\]
This is the first equality in \eqref{eq:flux}. The second follows from $q^2y^2=(q')^2$, $q^2z^2=Q^2$ and $\sigma c=e^{-f}p^2q^2F$.

At the bolt, $c$ is smooth and even, so $c'=O(t)$, and $\sigma=O(t^3)$. At infinity, by Lemma~\ref{lem:gauss}, we have
\[
\sigma c'=e^{-f}p^2q^2(F'-Fx)\to0,
\]
which also gives integrability of the right side of \eqref{eq:flux}. Integrating \eqref{eq:flux} over $[0,\infty)$ proves the last claim.
\end{proof}

The equation for $F$ in this proof also gives the sign of $F$, by the spectral gap of the drifted Laplacian.

\begin{lemma}\label{lem:monotone}
On a complete bolt branch, $F>0$ on $(0,\infty)$ and $0<\mu<1$.
\end{lemma}
\begin{proof}
By the proof of Lemma~\ref{lem:flux}, $F''-AF'+(\frac12-D)F=0$. Since $\rho=e^f/(pq^2)$ satisfies $(\rho^{-1})'=-A\rho^{-1}$, this is
\begin{equation}\label{eq:Fdiv}
(\rho^{-1}F')'=\rho^{-1}\bigl(D-\frac12\bigr)F .
\end{equation}
From \cites{BE,HN}, a complete Riemannian manifold with $\Ric+\Hess f\ge\frac12g$ satisfies the Poincar\'e inequality
\begin{equation}\label{eq:poincare}
\int_M|\nabla\varphi|^2e^{-f}\ \ge\ \frac12\int_M\varphi^2e^{-f}
\end{equation}
for every $\varphi$ with $\int_M(\varphi^2+|\nabla\varphi|^2)e^{-f}<\infty$ and $\int_M\varphi\,e^{-f}=0$; see also \cite{ChZ}*{Theorem~5}. For a radial Lipschitz function $\varphi=\varphi(t)$, the integrals in \eqref{eq:poincare} are constant multiples of $\int_0^\infty(\varphi')^2\rho^{-1}\,dt$, $\int_0^\infty\varphi^2\rho^{-1}\,dt$ and $\int_0^\infty\varphi\,\rho^{-1}\,dt$.

$F$ vanishes on no interval: otherwise $f$ would be constant on an open set, consequently on $M$ by analyticity, and $g$ would be Einstein with positive Einstein constant, hence compact. Suppose that $F$ has a zero in $(0,\infty)$. As $F=\mu t+O(t^3)$ with $\mu\neq0$ by Lemma~\ref{lem:orbits}, there is a first one, $t_1>0$. Let $t_2\in(t_1,\infty]$ be the next zero, or $t_2=\infty$ if there is none. For $i=1,2$ let $\varphi_i$ equal $F$ on $I_1=(0,t_1)$, respectively on $I_2=(t_1,t_2)$, and $0$ elsewhere. Multiply \eqref{eq:Fdiv} by $F$ and integrate over $I_i$. The boundary terms $\rho^{-1}FF'$ vanish: at zeros of $F$ trivially, at $t=0$ because $\rho^{-1}=e^{-f}pq^2$ vanishes there, and at infinity by Lemma~\ref{lem:gauss}, which also makes all integrals below finite. So
\[
\int_0^\infty(\varphi_i')^2\rho^{-1}\,dt=\int_0^\infty\left(\frac12-D\right)\varphi_i^2\rho^{-1}\,dt .
\]
Choose $(c_1,c_2)\neq(0,0)$ with $\int_0^\infty(c_1\varphi_1+c_2\varphi_2)\rho^{-1}\,dt=0$, and put $\varphi=c_1\varphi_1+c_2\varphi_2$. As the supports of $\varphi_1$ and $\varphi_2$ are disjoint, \eqref{eq:poincare} gives
\begin{eqnarray*}
\frac12\int_0^\infty\varphi^2\rho^{-1}\,dt\ &\le &\ \int_0^\infty(\varphi')^2\rho^{-1}\,dt\nonumber\\ &=&\ \frac12\int_0^\infty\varphi^2\rho^{-1}\,dt-\int_0^\infty D\varphi^2\rho^{-1}\,dt .
\end{eqnarray*}
Hence $$\int_0^\infty D\varphi^2\rho^{-1}\,dt\le0.$$ But $F$ has a fixed sign on $I_1$ and on $I_2$, so $\int_0^\infty\varphi_i\rho^{-1}\,dt\ne0$ for $i=1,2$, and therefore $c_1\ne0$. Near $t=0$ we have $D\ge x^2=t^{-2}+O(1)$ and $F=\mu t+O(t^3)$ with $\mu\ne0$, so $$\int_0^\infty D\varphi^2\rho^{-1}\,dt\ge c_1^2\int_{I_1}DF^2\rho^{-1}\,dt>0,$$ a contradiction. This proves that $F$ has no zero in $(0,\infty)$, and $F>0$ there because $f\to\infty$ by \eqref{eq:CZ}. Hence $\mu>0$, and $\mu<1$ by Lemma~\ref{lem:orbits}.
\end{proof}

\begin{remark}\label{rem:spectral}
The argument for $F>0$ in Lemma~\ref{lem:monotone} applies to every complete cohomogeneity-one Ricci shrinker with radial potential whose orbit space is a half-line and whose singular orbit has codimension at least two, provided that the boundary terms at infinity are controlled as in Lemma~\ref{lem:gauss}. Indeed, if $\mathrm{II}$ denotes the second fundamental form of the orbits, the Riccati equation $H'=-|\mathrm{II}|^2-\Ric(\partial_t,\partial_t)$ and \eqref{eq:soliton} give $$H'=F'-\frac12-|\mathrm{II}|^2.$$ Differentiating \eqref{eq:scalar} then yields $$F''-AF'+\left(\frac12-|\mathrm{II}|^2\right)F=0;$$ here $|\mathrm{II}|^2=D$.
\end{remark}

As a consequence, we exclude the untwisted bolt.

\begin{proposition}\label{prop:untwisted}
If $\varepsilon=0$, then $p=t$, $q^2=8$ and $f=1+t^2/4$. In particular, the untwisted bolt is excluded by irreducibility.
\end{proposition}
\begin{proof}
For $\varepsilon=0$, Lemma~\ref{lem:flux} gives
\[
\int_0^\infty e^{-f}p^2F(q')^2\,dt=0.
\]
Since $p>0$ and, by Lemma~\ref{lem:monotone}, $F>0$ for $t>0$, $q'\equiv0$, and \eqref{eq:q} reduces to $0=4/q-q/2$, so $q^2=8$.

Put $\kappa_0=-p''/p$. With $y=0$, \eqref{eq:p} gives $\kappa_0=\frac12-Fx$, and \eqref{eq:F} and \eqref{eq:xyA} give $F'=\frac12-\kappa_0$ and $x'=-\kappa_0-x^2$. From this, it follows that
\begin{align*}
\kappa_0'&=-F'x-Fx'\\
&=-\frac12x+\kappa_0x+F\kappa_0+Fx^2\\
&=F\kappa_0+x\bigl(\kappa_0-\frac12+Fx\bigr)\\
&=F\kappa_0 .
\end{align*}
Consequently, $e^{-f}\kappa_0$ is constant, and Lemma~\ref{lem:gauss} shows that such a constant is zero. Hence $p''=0$, $p=t$, and $F'=\frac12$ with $F(0)=0$ gives $F=t/2$. At the bolt $F=0$ and $R=1$, the scalar curvature of $(\mathbb S^2,8h)$, and therefore, $f(0)=1$ by the normalized equation (4) in Lemma~\ref{lem1}, and $f=1+t^2/4$. The metric is the product of the round sphere $(\mathbb S^2,8h)$ with the Gaussian plane, which is reducible.
\end{proof}

We summarize the reduction. Let $(M^4,g,f)$ be a locally irreducible GSRS in the setting of Lemma~\ref{lem:orbits}. This includes the simply connected case of Theorem~\ref{thm:main} by Proposition~\ref{prop:global}. Since $f$ is invariant by Subsection~\ref{ss:identities}, Lemmas~\ref{lem:orbits} and~\ref{lem:monotone} and Propositions~\ref{prop:Q} and~\ref{prop:untwisted} give the following:
\begin{itemize}
\item[(a)] the orbit space is $[0,\infty)$, and the singular orbit $N$ is a twisted bolt ($\varepsilon=1$) of some degree $m\ge1$;
\item[(b)] $M$ is the normal bundle of $N$, that is, $\mathcal O(-m)\to\CP^1$ up to orientation;
\item[(c)] $F>0$ on $(0,\infty)$ and $0<\mu<1$;
\item[(d)] $0<Q<1$ and $Q'>0$ for $t>0$.
\end{itemize}
From now on $\varepsilon=1$, and we work along such a complete twisted bolt. Until the simply connected case is completed in Subsection~\ref{ss:final}, neither \textup{\textbf{(H)}} nor local irreducibility is used again: we only use the radial equations along a complete twisted bolt, together with (a)--(d) and the lemmas of Subsections~\ref{ss:endpoint}--\ref{ss:flux}.

\section{The mirror defect and a Sturm--Liouville equation}\label{sec:defect}
By Remark~\ref{rem:mirror}, a $U(2)$-invariant metric is K\"ahler for $J_+$ when $qq'=p$, and for $J_-$ when $qq'=-p$. In this section we study the two defects $qq'-p$ and $qq'+p$ along a complete twisted bolt. In summary:
\begin{itemize}
\item the first defect has a sign, and it vanishes identically only on the FIK shrinker;
\item for any other solution the mirror defect $qq'+p$ must change sign, finitely many times, on a bounded set;
\item a weighted form of the mirror defect solves a linear second-order equation, so its sign changes can be controlled by Sturm comparison.
\end{itemize}

\subsection{The Riccati equation}\label{ss:defect}
Recall from Subsection~\ref{ss:bolts} that $\vt=qq'/p$ and $w=\vt+1$. Thus the K\"ahler conditions $qq'=p$ and $qq'=-p$ read $\vt=1$ and $\vt=-1$, and the sign of the mirror defect $qq'+p=pw$ is the sign of $w$. We first compute the values of $\vt$ and $c=F/p$ at the bolt.

\begin{lemma}\label{lem:boltvalues}
At a twisted bolt of degree $m$, one has
\[
q''(0)=\frac2r-\frac r4,\qquad p'''(0)=m\Bigl(\mu-\frac4{r^2}\Bigr),
\]
and the smooth even functions $\vt$ and $c$ satisfy
\[
\vt(0)=\frac{2-r^2/4}{m},\qquad c(0)=\frac\mu m .
\]
Moreover, $R(0)=2-2\mu$.
\end{lemma}
\begin{proof}
By the smoothness conditions at the bolt, we have
\[
p(t)=mt+p_3t^3+O(t^5),\qquad
q(t)=r+q_2t^2+O(t^4),\qquad
F(t)=\mu t+O(t^3).
\]
Substituting these expansions into \eqref{eq:q} and \eqref{eq:p}, respectively, we determine $q_2$ and $p_3$ by comparing the constant and linear terms, respectively.

\begin{itemize}
\item In \eqref{eq:q}, we have $x=1/t+O(t)$ and $q'=2q_2t+O(t^3)$, so $(F-x)q'\to-2q_2$, while $(q')^2/q\to0$, $2p^2/q^3\to0$, $4/q\to4/r$ and $q/2\to r/2$. Comparing with $q''(0)=2q_2$ gives $4q_2=4/r-r/2$, so that
\[
q''(0)=\frac{2}{r}-\frac{r}{4}.
\]

\item In \eqref{eq:p}, we have $F-2y=(\mu-4q_2/r)t+O(t^3)$ and $p^3/q^4=O(t^3)$. The coefficient of $t$ yields
\[
6p_3=m\left(\mu-\frac{4q_2}{r}-\frac12\right)=m\left(\mu-\frac{4}{r^2}\right).
\]
\end{itemize}

Since $Q=mt/r+O(t^3)$ and $q'=q''(0)t+O(t^3)$, we get
\[
\vt(0)=\frac{rq''(0)}{m}=\frac{(2-r^2/4)}{m}.
\]
Also $c=F/p\to\mu/m$.

Finally, at the bolt, using that $H=1/t+O(t),$ we have
\[
\Delta f=f''+HF\to\mu+\mu=2\mu.
\]
In particular, Lemma~\ref{lem1} (1) gives $R(0)=2-2\mu$.
\end{proof}

We are going to see that $\vt$ satisfies a Riccati equation driven by the derivative of $c=F/p$, and $c$ itself solves the flux equation \eqref{eq:flux}.

\begin{lemma}\label{lem:riccati}
Let $\Phi=\sigma c'$. On $(0,\infty)$, we have
\begin{equation}\label{eq:riccati}
\vt'=z(\vt^2-1)+\frac{q^2\Phi}{2\sigma},\qquad \Phi'=2\sigma z^2c\,(\vt^2-1) .
\end{equation}
\end{lemma}
\begin{proof}
Substituting \eqref{eq:p} into \eqref{eq:F} yields
\[
F'-Fx=2\Bigl(\frac{q''}q-xy+z^2\Bigr).
\]
As $c'=(F'-Fx)/p$, $q^2y=qq'$ and $q^2z^2=S$, this gives
\[
\frac{q^2c'}2=\frac{qq''-x\,qq'+S}{p} .
\]
On the other hand, $$\vt'=\frac{(qq')'}{p}-x\vt=\frac{\bigl((q')^2+qq''-x\,qq'\bigr)}{p}.$$ Subtracting, and using $(q')^2=S\vt^2$ and $S/p=z$, we obtain
\[
\vt'-\frac{q^2c'}2=\frac{(q')^2-S}{p}=z(\vt^2-1),
\]
which is the first equation. The second is \eqref{eq:flux} with $\varepsilon=1$, because $y=z\vt$.
\end{proof}

The Riccati equation has a one-sided consequence. The K\"ahler defect $\vt-1$ cannot change sign, and unless the metric is K\"ahler, the mirror defect must change sign.

\begin{proposition}
\label{prop:alternative}
On a complete twisted bolt, either $\vt\equiv1$, so that $q'=Q$, or $\vt<1$ on $(0,\infty)$ and $w$ takes both signs. Moreover, every zero $t_0>0$ of $w$ is transverse, with $\operatorname{sign}c'(t_0)=\operatorname{sign}w'(t_0)\ne0$.
\end{proposition}
\begin{proof}
The argument rests on the flux $\Phi=\sigma c'$. By Lemma~\ref{lem:flux}, it tends to $0$ as $t\to0$ and as $t\to\infty$, while by \eqref{eq:riccati} its derivative $\Phi'=2\sigma z^2c\,(\vt-1)w$ has the sign of $(\vt-1)w$, because $c=F/p>0$ by Lemma~\ref{lem:monotone} and $\sigma>0$ on $(0,\infty)$.

We first show that $\vt\le1$. Suppose that $\vt>1$ on a maximal interval $(a_1,b_1)$. There $w>0$ as well, so $\Phi'>0$ and $\Phi$ is strictly increasing. Its value at the left end is nonnegative.
\begin{itemize}
\item If $a_1>0$, then $\vt(a_1)=1$ and $\vt'(a_1)\ge0$, and \eqref{eq:riccati} gives $\Phi(a_1)=2\sigma\vt'(a_1)/q^2\ge0$.
\item If $a_1=0$, then $\Phi(a_1)=0$.
\end{itemize}
Hence $\Phi>0$ on $(a_1,b_1)$. The interval cannot end at a finite $b_1$. There $\vt(b_1)=1$, so \eqref{eq:riccati} gives $\vt'(b_1)=q^2\Phi(b_1)/(2\sigma)>0$, whereas a function that exceeds $1$ on $(a_1,b_1)$ and equals $1$ at $b_1$ has $\vt'(b_1)\le0$. Nor can the interval be unbounded, because then $\Phi$ would be positive and increasing on $(a_1,\infty)$ and could not tend to $0$. Therefore $\vt\le1$.

Next, $\vt-1$ either vanishes identically or never vanishes. Suppose $\vt(t_0)=1$ for some $t_0>0$. As $\vt\le1$, the point $t_0$ is a maximum of $\vt$, so $\vt'(t_0)=0$, and \eqref{eq:riccati} gives $\Phi(t_0)=0$. Now regard $p$, $q$, $c$, $\sigma$ and $z$ as given functions of $t$. Then the pair $(\vt,\Phi)$ solves \eqref{eq:riccati}, a system whose right side is smooth on $(0,\infty)\times\R^2$, because $\sigma>0$. The pair $(1,0)$ solves the same system and agrees with $(\vt,\Phi)$ at $t_0$. By uniqueness, $\vt\equiv1$. Thus either $\vt\equiv1$, which is the K\"ahler branch $q'=Q$, or $\vt<1$ on $(0,\infty)$.

The same argument controls the zeros of $w$. The pair $(-1,0)$ also solves \eqref{eq:riccati}, so a zero of $w$ at which $\Phi=0$ would force $\vt\equiv-1$, that is, $q'=-Q$. Hence, the metric would be K\"ahler for $J_-$, and completeness excludes this. Indeed, by Proposition~\ref{prop:Q}, $Q$ is increasing, so $q'\le-Q(t_1)<0$ for $t\ge t_1>0$, and $q$ would vanish in finite time. Hence $\Phi(t_0)\ne0$ at every zero $t_0>0$ of $w$, and there $$w'(t_0)=\vt'(t_0)=\frac{q^2\Phi(t_0)}{2\sigma}$$ by \eqref{eq:riccati}. As $\Phi=\sigma c'$, we get $\operatorname{sign}w'(t_0)=\operatorname{sign}c'(t_0)\ne0$. In particular, the zeros of $w$ on $(0,\infty)$ are transverse and isolated.

It remains to show that $w$ changes sign when $\vt<1$. In that case $$\Phi'=2\sigma z^2c\,(\vt-1)w$$ has the sign of $-w$. If $w$ kept one sign, $\Phi'$ would have the opposite sign and, by the previous paragraph, would vanish only on a discrete set. Its integral over $(0,\infty)$ would then be nonzero. But this integral equals $\lim_{t\to\infty}\Phi-\lim_{t\to0}\Phi=0$. So $w$ takes both signs.
\end{proof}

We now identify the K\"ahler branch. When $\vt\equiv1$ the metric is K\"ahler for $J_+$, and the equations can be integrated explicitly.

\begin{proposition}\label{prop:kahler}
If $\vt\equiv1$ on a complete twisted bolt, then $m=1$, $r^2=4$, $F=p/\sqrt2$ and $\mu=1/\sqrt2$, and the solution is the FIK shrinker.
\end{proposition}
\begin{proof}
If $q'=Q$, then $q''(0)=Q'(0)=m/r$, and Lemma~\ref{lem:boltvalues} gives $m/r=2/r-r/4$, that is, $r^2=2(4-2m)$. Since $r^2>0$, this forces $m=1$ and $r^2=4$. By \eqref{eq:riccati}, $\vt\equiv1$ gives $\Phi\equiv0$, that is, $c'\equiv0$, so $F=cp$ with $c=c(0)=\mu$.

Put $s=q^2$ and $\Theta(s)=p^2$. Then
\[
s'=2qq'=2p\quad \hbox{and} \quad \Theta_s=2\frac{pp'}{s'}=p'.
\]
With $q'=p/q$ we have
\[
q''=\frac{p'}{q}-\frac{p^2}{q^3}.
\]
Substituting this and $F=cp$ into \eqref{eq:q} and multiplying by $q$ gives
\[
2p'=cp^2-\frac{2p^2}{q^2}+4-\frac{q^2}2,\qquad\text{that is,}\qquad 2\Theta_s=c\Theta-\frac{2\Theta}s+4-\frac s2 .
\]
Multiplying by $\frac12se^{-cs/2}$, this becomes
\begin{equation}\label{eq:Vlinear}
\frac{d}{ds}\bigl(se^{-cs/2}\Theta\bigr)=se^{-cs/2}\Bigl(2-\frac s4\Bigr),\qquad \Theta(s_0)=0,\quad s_0=4 .
\end{equation}
Since $q'=Q\ge Q(t_1)>0$ for $t\ge t_1$, we have $s\to\infty$ along the solution. Moreover, $df/ds=F/s'=c/2.$ Thus,
\[
f=f(0)+\frac{c}{2}(s-s_0),
\]
and Lemma~\ref{lem:gauss} gives $se^{-cs/2}\Theta\to0$ as $s\to\infty$. Integrating \eqref{eq:Vlinear} over $[s_0,\infty)$, with $\beta=c/2$ and $s_0=4$, yields
\begin{align*}
0&=\int_{s_0}^\infty s\left(2-\frac s4\right)e^{-\beta s}\,ds\\
&=e^{-\beta s_0}\left(\frac{2s_0}\beta+\frac2{\beta^2}-\frac{s_0^2}{4\beta}-\frac{s_0}{2\beta^2}-\frac1{2\beta^3}\right)\\
&=e^{-4\beta}\left(\frac{4}\beta-\frac1{2\beta^3}\right).
\end{align*}
Therefore $\beta^2=1/8$ and $c=1/\sqrt2$. Equation \eqref{eq:Vlinear} with these data has a unique solution, and it is the FIK shrinker \cite{FIK}. So, the proof is completed.
\end{proof}

By Proposition~\ref{prop:global} and the last paragraph of Remark~\ref{rem:mirror}, the complex structure $J$ in \textup{\textbf{(H)}} is $\pm J_+$ or $\pm J_-$ on the principal part, and both cases occur. Indeed, on the FIK shrinker $qq'=p$, so the condition of Remark~\ref{rem:mirror} for $J_-$ reads $v'=-2q'/q$. Thus $q^{-4}g$ is K\"ahler for $J_-$, while $g$ is not, since the fundamental form of $J_-$ has differential $$2(qq'+p)\,dt\wedge\omega_h=4p\,dt\wedge\omega_h.$$ Here $q$ is smooth and positive at the bolt, and $J_-$ extends smoothly across the bolt, as it agrees with $J_+$ on the horizontal planes and with $-J_+$ on the planes spanned by $e_0$ and $e_1$, which become the normal planes at the bolt. So, the FIK shrinker satisfies \textup{\textbf{(H)}} also with $J=J_-$ and $u=-2\log q$. In particular, the proof of Theorem~\ref{thm:main} shows that $g$ is K\"ahler for $J_+$, which need not be the structure in \textup{\textbf{(H)}}.

From now on we consider the non-K\"ahler case $\vt<1$, in which the mirror defect changes sign by Proposition~\ref{prop:alternative}. We first show that $w$ is positive near infinity, so that the negative set $\cE$ is bounded. This holds on every complete twisted bolt.

\begin{proposition}
\label{prop:tail}
On every complete twisted bolt there are $T,c_*>0$ such that $y+z\ge c_*/t$, hence $w>0$, for $t\ge T$.
\end{proposition}
\begin{proof}
By \eqref{eq:Q-bounds}, Lemma~\ref{lem:tail-reg} applies; we use its notation, including the kernel $\mathcal K$ and the constant $q_0$. By \eqref{eq:backward},
\[
y(t)=\frac12\int_t^\infty \mathcal K(t,s)\,ds-\int_t^\infty \mathcal K(t,s)\,\frac{4-2Q(s)^2}{q(s)^2}\,ds .
\]
The first term is positive. For the second, since $|y|\le C/s\le C/t$ on $[t,\infty)$, we have $q(s)\ge q(t)e^{-C(s-t)/t}$. This together with
\[
A(s)\ge t/2-C_0\quad \hbox{and}\quad 4-2Q^2\le4,
\]
gives, for $t\ge1$ and $C'=C_0+2C$,
\begin{equation*}
\int_t^\infty \mathcal K(t,s)\frac{4-2Q^2}{q^2}\,ds\le\frac4{q(t)^2}\int_0^\infty e^{-(t/2-C_0-2C/t)v}\,dv\le\frac4{q(t)^2(t/2-C')} .
\end{equation*}
Hence $y\ge-C/(tq^2)$ for large $t$. Now let $\gamma=Q(T_0)>0$. Since $Q$ increases, $z=Q/q\ge\gamma/q$ for $t\ge T_0$, and $q\ge q_0$, so
\[
y+z\ \ge\ \frac1q\Bigl(\gamma-\frac{C}{tq}\Bigr)\ \ge\ \frac{\gamma}{2q}
\]
for large $t$. Finally, $q'=Q\vt\le Q<1$ by Propositions~\ref{prop:Q} and~\ref{prop:alternative}, so $q\le r+t$, and $y+z\ge c_*/t$ for large $t$, with $c_*=\gamma/4$. Thus $w=(y+z)/z>0$, as asserted.
\end{proof}

Near the bolt, $w$ is positive as soon as $\vt(0)>-1$. This combined with Proposition~\ref{prop:tail} confines the zeros of $w$ to a compact subset of $(0,\infty)$. Recall that $\cE=\{w<0\}$, and that entries and exits are the downward and upward zeros of $w$ (see Subsection~\ref{ss:bolts}). We point out that the hypothesis $\vt(0)>-1$ is verified in Section~\ref{sec:combined}, from the bolt inequality of Lemma~\ref{lem:global-B}.

\begin{proposition}\label{prop:excursion}
Let the bolt be complete, with $\vt<1$ on $(0,\infty)$ and $\vt(0)>-1$. Then $w$ has finitely many zeros in $(0,\infty)$, all transverse, and their number is even and positive. In particular $\cE$ is a nonempty finite union of intervals $(t_1,t_2)$ with $0<t_1<t_2<\infty$. Each $t_1$ is an entry and each $t_2$ is an exit.
\end{proposition}
\begin{proof}
Since $w(0)=\vt(0)+1>0$, we have $w>0$ on some interval $[0,\delta)$. By Proposition~\ref{prop:tail}, $w>0$ on $[T,\infty),$ and by Proposition~\ref{prop:alternative}, the zeros of $w$ are transverse, hence isolated, so only finitely many lie in $[\delta,T]$.

Because $w$ changes sign at each zero and is positive near both endpoints, entries and exits alternate, beginning with an entry and ending with an exit. Therefore, their number is even. Furthermore, by Proposition~\ref{prop:alternative}, it is positive because $w$ takes both signs.
\end{proof}

\subsection{A Sturm--Liouville equation for the mirror defect}\label{ss:SL}
In this subsection, we shall show that the zeros of the mirror defect are the zeros of a solution of a linear second-order equation (Lemma~\ref{lem:weighted}). This makes Sturm comparison available. Throughout this subsection we consider a twisted-bolt solution and write
\[
\nu=qQ'=P-Qq' .
\]
This identity holds because $qQ'=q(p/q)'=p'-pq'/q$. Since $q'=\vt Q$, we have $Qq'=S\vt$ and $P=\nu+S\vt$. Define the transported defect and its coefficient by
\[
\Gamma =pF+\frac12q^2+2S-2P-4,\qquad \Lambda=8+4P-6S-2S\vt.
\]
The weighted mirror defect satisfies a first-order equation involving $\Gamma$, and $\Lambda$ appears in the derivative of $\Gamma$.

\begin{lemma}\label{lem:weighted}
Put $\cZ=e^{-f}p(qq'+p)=e^{-f}p^2w$ and $\rho=e^{f}/(pq^2)$. Then $\Gamma(0)=r^2/2-4-2m$, and
\begin{equation}\label{eq:weighted}
\cZ'=-e^{-f}p\,\Gamma,\qquad \left(\frac{\Gamma}{q^2}\right)'=\rho\,\frac{\Lambda}{q^2}\,\cZ .
\end{equation}
Consequently,
\begin{equation}\label{eq:SL}
(\rho\,\cZ')'+\rho\,\frac{\Lambda}{q^2}\,\cZ=0 .
\end{equation}
\end{lemma}
\begin{proof}
At the bolt $pF\to0$, $S\to0$, $P\to m$ and $q^2\to r^2$, which gives $\Gamma(0)=r^2/2-4-2m$.

Multiplying \eqref{eq:q} by $q$ and adding $(q')^2$ gives
\[
(qq')'=(F-x)\,qq'+4-2S-\frac12q^2,
\]
since $2p^2/q^2=2S$. As $(e^{-f}p)'=(x-F)\,e^{-f}p$ and $xp=P$, it follows that
\begin{eqnarray*}
\cZ'&=& e^{-f}p\bigl((x-F)(qq'+p)+(qq')'+P\bigr)\nonumber\\&=&e^{-f}p\bigl(2P-pF+4-2S-\frac12q^2\bigr)\nonumber\\&=&-e^{-f}p\,\Gamma .
\end{eqnarray*}
For the second identity in \eqref{eq:weighted}, we use \eqref{eq:F} to infer
\[
pF'=\frac12p+p''+2pq''/q,
\]
so that
\begin{align*}
\Gamma'&=PF+pF'+qq'+2S'-2p''\\
&=PF+\frac12p-p''+2p\,\frac{q''}q+qq'+2S'.
\end{align*}
Insert \eqref{eq:p}, \eqref{eq:q} and $S'=2QQ'=2p(P-Qq')/q^2$. After combining terms we obtain
\[
\Gamma'=2pFy-2py^2+\frac{(8-6S)p}{q^2}+qq'+\frac{4p(P-Qq')}{q^2}.
\]
Subtracting $2y\Gamma=2pFy+qq'+4Sy-4Py-8y$ removes the remaining $F$-terms and the term $qq'$. Multiplying by $q$, one deduces that
\[
q(\Gamma'-2y\Gamma)=-2Q(q')^2+(8+4P-6S)\,Q+(8+4P-8S)\,q' .
\]
This equals $(q'+Q)\Lambda=Qw\Lambda$, as one checks by expanding with $Qq'=S\vt$. Hence
\[
\left(\frac{\Gamma}{q^2}\right)'=\frac{\Gamma'-2y\Gamma}{q^2}=\frac{zw\Lambda}{q^2}=\rho\,\frac{\Lambda}{q^2}\,\cZ ,
\]
because $Q/q=z$ and $zw=pw/q^2=\rho\cZ$. Finally, $\rho\cZ'=-\Gamma/q^2$, so $$(\rho\cZ')'=-(\Gamma/q^2)'=-\rho\Lambda q^{-2}\cZ,$$ which is \eqref{eq:SL}.
\end{proof}

Thus the zeros of $qq'+p$ at positive times are the zeros of a solution of \eqref{eq:SL}, and every bounded excursion is a nodal interval of $\cZ$.

\subsection{The Picone criterion}\label{ss:picone}
The classical Picone argument shows that a solution of \eqref{eq:SL} cannot vanish at both ends of an interval on which the equation admits a positive supersolution. We state this criterion in terms of a positive weight $h$. The factor $e^{-f}pq$ is then absorbed into the operator, which allows us to write the weights of Sections~\ref{sec:weights} and~\ref{sec:combined} as functions of $S$ alone.

\begin{proposition}
\label{prop:picone}
For a positive $C^2$ function $h$ put
\[
\mathfrak L h=\left(\frac{h'-(A+y)h}q\right)'+\frac{\Lambda}{q^3}\,h .
\]
Then $\mathfrak Lh=(\rho\psi')'+\rho\Lambda q^{-2}\psi$ for $\psi=e^{-f}pqh$; that is, $\mathfrak Lh$ is the operator of \eqref{eq:SL} applied to $\psi$. Let $0<t_1<t_2$, with $w(t_1)=0$ and $w<0$ on $(t_1,t_2)$. If $h$ is positive and $C^2$ on $[t_1,t_2]$ and $\mathfrak Lh\le0$ on $(t_1,t_2)$, then $w(t_2)\ne0$.
\end{proposition}
\begin{proof}
The weight $\psi=e^{-f}pqh$ is chosen so that $\rho e^{-f}pq=1/q$. As $$(e^{-f}pq)'=(x+y-F)\,e^{-f}pq=-(A+y)\,e^{-f}pq,$$ this gives
\[
\rho\psi'=\frac{h'-(A+y)h}{q}\qquad\text{and}\qquad \rho\frac{\Lambda}{q^2}\,\psi=\frac{\Lambda}{q^3}\,h ,
\]
which is the identification of $\mathfrak L$.

Suppose $w(t_2)=0$. Then $\cZ=e^{-f}p^2w$ solves \eqref{eq:SL}, vanishes at $t_1$ and $t_2$, and is negative on $(t_1,t_2)$, while $\psi>0$ on $[t_1,t_2]$; as $t_1>0$, all coefficients are smooth there. Picone's identity \cite{Pic10} (see also \cite{Har02}*{Chapter~XI}) gives
\begin{equation}\label{eq:picone-identity}
\Bigl(\frac{\rho\cZ}{\psi}\,(\psi\cZ'-\cZ\psi')\Bigr)'=\rho\Bigl(\cZ'-\frac{\cZ\psi'}\psi\Bigr)^2-\frac{\cZ^2}{\psi}\,\mathfrak Lh .
\end{equation}
The function differentiated on the left vanishes at $t_1$ and $t_2$, and $\mathfrak Lh\le0$, so integrating \eqref{eq:picone-identity} over $[t_1,t_2]$ gives
\[
0=\int_{t_1}^{t_2}\rho\Bigl(\cZ'-\frac{\cZ\psi'}\psi\Bigr)^2dt-\int_{t_1}^{t_2}\frac{\cZ^2}\psi\,\mathfrak Lh\,dt
\ \ge\ \int_{t_1}^{t_2}\rho\Bigl(\cZ'-\frac{\cZ\psi'}\psi\Bigr)^2dt .
\]
So $\cZ'-\cZ\psi'/\psi=\psi\,(\cZ/\psi)'\equiv0$, and $\cZ/\psi$ is constant on $[t_1,t_2]$. It vanishes at $t_2$, which contradicts $\cZ<0$ on $(t_1,t_2)$.
\end{proof}

The residual of the constant weight $h=1$ is the starting point for the weights of Section~\ref{sec:weights}.

\begin{lemma}\label{lem:L1}
With $w=\vt+1$, we have
\begin{equation}\label{eq:L1}
q^3\,\mathfrak L1=4+4P-3S-\frac{P^2}{S}-Sw^2 .
\end{equation}
\end{lemma}
\begin{proof}
For $h=1$ we have
\[
\mathfrak L1=-\frac{(A+y)'}q+\frac{(A+y)q'}{q^2}+\frac{\Lambda}{q^3},
\]
that is,
\[
q^3\mathfrak L1=q^2\bigl((A+y)y-(A+y)'\bigr)+\Lambda.
\]
By \eqref{eq:xyA}, one sees that
\begin{align*}
(A+y)'&=\frac12+D+Ay+\frac4{q^2}-2z^2-\frac12\\
&=x^2+y^2+(A+y)y+\frac{4-2S}{q^2},
\end{align*}
where we used that $D=x^2+2y^2$ and $z^2=S/q^2$. Taking into account that $q^2x^2=P^2/S$ and $q^2y^2=(q')^2=S\vt^2$, we get
\begin{equation}
\label{eq:L1-theta}
q^3\mathfrak L1=\Lambda-4+2S-\frac{P^2}S-S\vt^2 .
\end{equation}
Substituting $\Lambda=8+4P-6S-2S\vt$ and $\vt=w-1$ into \eqref{eq:L1-theta} proves \eqref{eq:L1}.
\end{proof}

\section{The clock system and the bound \texorpdfstring{$B<1$}{B<1}}\label{sec:clock}
To compare the mirror defect with test functions, we need quantitative information along the whole trajectory, not only near the bolt or at infinity. On a twisted bolt the squared Hopf ratio $S=Q^2$ increases strictly from $0$ (see Proposition~\ref{prop:Q}), so it can serve as the independent variable. The key quantity is
\[
B=\frac{\nu}{1-S}=\frac{qQ'}{1-Q^2}
\]
which measures how fast $S$ approaches $1$; it is the quantity $\chi$ of \cite{RT}*{Section~6}. In terms of the clock $\tau$ of Subsection~\ref{ss:clock}, $$B=-\frac12\,\frac{d}{d\tau}\log(1-S).$$ At the bolt $B=m$, and completeness forces $B\to0$ at infinity. Comparing $B$ with constant thresholds gives the two results of this section.

The value $2$ cannot be crossed from above, and this forces degree one (Proposition~\ref{prop:degree}). In degree one the value $1$ is never reached again, so $B<1$ off the bolt, and the initial data satisfy the bolt inequality $r^2(1+2\mu)<12$ (see Lemma~\ref{lem:global-B}). Thus, the bound $B<1$ controls the residual of the comparison weight in Section~\ref{sec:weights}, and the bolt inequality supplies the initial bounds used in Section~\ref{sec:combined} to delay the first zero.

\subsection{The clock system}\label{ss:clock}
Deng and Wang \cite{DeWa26}*{\S3} used the squared Hopf ratio as independent variable for steady solitons. In their notation, where $b$ is the base warping function, the variables are $Q^2$, $b'/Q$ and $bQ'$, that is, our $S$, $\vt$ and $\nu$. Law independently uses the same squared ratio in his steady comparison argument \cite{Law26}*{Sections~2.3--2.4}.

From Proposition~\ref{prop:Q}, on a twisted bolt $\nu=qQ'>0$ off the bolt, and $dS/dt=2QQ'=2z\nu>0$, since $Q/q=z$. So $S$ increases strictly and runs through $[0,S_\infty)$, where $S_\infty=\lim Q^2\le1$. We measure time by the clock
\[
\tau(t)=\int_0^tz(s)\,ds,\qquad z=\frac p{q^2},
\]
and a dot denotes $d/d\tau$. As $p$ is odd and $q$ is even, $\tau=mt^2/(2r^2)+O(t^4)$, so every smooth even function of $t$ is a smooth function of $\tau$ near the bolt. Besides $S$, $B$ and $\vt=qq'/p$, we use
\[
L=\frac{q^2}{2},\qquad c=\frac Fp,\qquad K=cL=\frac{Fq^2}{2p},\qquad V=K-\vt .
\]
By Lemma~\ref{lem:monotone}, $F>0$ off the bolt, so $K>0$ there. In the clock, $\vt=d(\log q)/d\tau$ and $K=\frac12\,df/d\tau$. We write subscripts for $d/dS$, so that $X_S=\dot X/(2\nu)$ for any function $X$ along the solution.

\begin{proposition}\label{prop:clock}
Along a twisted bolt, we have
\begin{equation}\label{eq:clock1}
\dot S=2(1-S)B,\qquad \dot B=2(B^2+VB-2),
\end{equation}
\begin{equation}\label{eq:clock2}
\dot L=2\vt L,\qquad \dot\vt=\vt^2-1+L\dot c,\qquad \dot V=2\vt V+\vt^2+1 .
\end{equation}
These equations extend to the bolt, where $S=0$, $B=m$, $\vt=(2-r^2/4)/m$, $L=r^2/2$ and $K=\mu r^2/(2m)$. Moreover, $P=\nu+S\vt$ and $pF=2SK$.
\end{proposition}
\begin{proof}
Throughout we use the identities
\[
q'=Q\vt,\qquad qQ=p,\qquad \frac{p^2}{q^2}=S,\qquad Qq'=S\vt .
\]
The last one and $\nu=P-Qq'$ yield $P=\nu+S\vt$, and $2SK=(p^2/q^2)(Fq^2/p)=pF$.

As $dS/dt=2z\nu$, we have $$\dot S=2\nu=2(1-S)B.$$ Next, differentiating $B=qQ'/(1-Q^2)$ and using (\ref{eq:Q2l}), one obtains that
\[
B'=(F-2y)B+2z(B^2-2),
\]
which is \cite{RT}*{Eq. (6.1)}, where $B$ is denoted by $\chi$. Dividing by $z$ and using $F/z=2K$ and $y/z=\vt$ gives the second equation in \eqref{eq:clock1}.

Clearly $\dot L=qq'/z=\vt q^2=2\vt L$. Dividing the first equation in \eqref{eq:riccati} by $z$, and using $q^2\Phi/(2\sigma z)=q^2c'/(2z)=L\dot c$, gives the equation for $\dot\vt$. Finally, $K=cL$ gives $$\dot K=2\vt K+L\dot c,$$ so that $$\dot V=\dot K-\dot\vt=2\vt K-\vt^2+1=2\vt V+\vt^2+1.$$

As $t\to0$ we have $P\to m$ and $Q,q'\to0$, so $\nu=P-Qq'\to m$ and $B\to m$. Moreover, $L=q^2/2\to r^2/2$, and by Lemma~\ref{lem:boltvalues}, we get $$\vt\to\frac{(2-r^2/4)}{m}\qquad\hbox{and}\qquad K=\frac{cq^2}{2}\to \frac{\mu r^2}{2m}.$$ All these functions are smooth and even in $t$, hence smooth in $\tau$, so \eqref{eq:clock1}--\eqref{eq:clock2} extend to $\tau=0$.
\end{proof}

The equations \eqref{eq:clock1}--\eqref{eq:clock2} do not contain the soliton constant, and they hold verbatim for steady solitons. What distinguishes the shrinking case is the sign of $K$: here $K>0$, whereas $F<0$, and hence $K<0$, on complete steady bolts \cite{RT}*{Lemma~4.2}. The positivity of $K$, together with the values at the bolt and the decay at infinity, is what the barriers below and the estimates of Section~\ref{sec:combined} rely on.

\subsection{The threshold at two and degree one}\label{ss:threshold2}
In \eqref{eq:clock1}, the equation for $B$ involves the other variables only through $V=K-\vt$, and $V>-1$ because $K>0$ and $\vt\le1$. At $B=2$ it gives $\dot B=4(V+1)>0$, so the value $2$ acts as a one-sided barrier. For steady solitons $K<0$ and this argument fails; indeed, complete steady bolts exist in every degree \cite{RT}*{Theorem~1.1}.

\begin{lemma}\label{lem:B}
On a complete twisted bolt put $B=\nu/(1-S)$. If $B\ge2$ at some point, possibly at the bolt, then $B\ge2$ at all later points.
\end{lemma}
\begin{proof}
At a point where $B=2$, \eqref{eq:clock1} gives $$\dot B=4(V+1)=4(K+1-\vt)>0.$$ Indeed, $\vt\le1$ by Proposition~\ref{prop:alternative}, and $K>0$, also at the bolt, where $K=\mu r^2/(2m)$ and $\mu>0$ by Lemma~\ref{lem:monotone}. Now suppose that $B(\tau_0)\ge2$ and $B(\tau_2)<2$ for some $\tau_2>\tau_0\ge0$, and let $\tau_1$ be the last point of $[\tau_0,\tau_2)$ with $B(\tau_1)=2$. Then $B<2$ on $(\tau_1,\tau_2]$, so $\dot B(\tau_1)\le0$, a contradiction. As \eqref{eq:clock1} holds up to the bolt, this includes $\tau_0=0$.
\end{proof}

We now show that completeness forces $B$ to decay.

\begin{lemma}\label{lem:Btail}
On every complete twisted bolt, $B(t)=O(1/t)$ at infinity. In par\-ti\-cu\-lar $B(t)\to0$, even if $\lim Q(t)=1$.
\end{lemma}
\begin{proof}
By Proposition~\ref{prop:Q}, $0<Q<1$ and $Q'>0$. Integrate \eqref{eq:Qeq} from $t$ to infinity, using Lemma~\ref{lem:gauss} for the boundary term, and divide by $e^{-f(t)}q(t)^2(1-Q(t)^2)$. Since $1-Q(s)^2\le1-Q(t)^2$ for $s\ge t$ and $Q\le1$, one deduces that
\begin{align*}
0<B(t)&=\frac{4}{q(t)^2}\int_t^\infty e^{f(t)-f(s)}q(s)Q(s) \frac{1-Q(s)^2}{1-Q(t)^2}\,ds\\
&\le \frac4{q(t)^2}\int_t^\infty e^{f(t)-f(s)}q(s)\,ds.
\end{align*}

Lemmas~\ref{lem:shape} and~\ref{lem:tail-reg} give $A=t/2+O(1)$, $H=O(1/t)$, $|y|\le C/t$ and $q(t)\ge q_0>0$ on the tail. Thus $F=A+H\ge t/4$ for large $t$. For $s\ge t$ we have
\[
f(s)-f(t)\ge(t/4)(s-t)\quad\hbox{and}\quad q(s)\le q(t)\exp(C(s-t)/t).
\]
Then, integration bounds $B(t)$ by $\frac{4}{q(t)(t/4-C/t)}$ for all sufficiently large $t$.
\end{proof}

Since $B(0)=m$, a degree $m\ge2$ would force the trajectory to remain above $B=2$, contradicting its decay to zero.

\begin{proposition}\label{prop:degree}
Let $(M^4,g,f)$ be a locally irreducible GSRS in the setting of Lemma~\ref{lem:orbits}. Then the orbit space is a half-line, and the singular orbit $N$ is a twisted bolt of degree $m=1$. Up to orientation, $M$ is equivariantly diffeomorphic to $\mathcal O(-1)\to\CP^1$, with $N$ as its zero section. Moreover $F>0$ off $N$ and $0<\mu<1$.
\end{proposition}
\begin{proof}
By the summary at the end of Section~\ref{sec:reduction}, the orbit space is a half-line, the singular orbit is a twisted bolt $N$ of some degree $m\ge1$, $M$ is $\mathcal O(-m)$ up to orientation, $F>0$ off the bolt, and $0<\mu<1$. Proposition~\ref{prop:alternative} yields $\vt\le1$, and $K>0$ off the bolt since $F>0$. If $m\ge2$, then $B(0)=m\ge2$, and Lemma~\ref{lem:B} gives $B\ge2$ for all $t\ge0$. This contradicts $B(t)\to0$ (Lemma~\ref{lem:Btail}). Therefore, we must have $m=1$ and this finishes the proof.
\end{proof}

\subsection{The threshold at one}\label{ss:threshold1}
In degree one, $B(0)=1$, and we now show that $B<1$ at every later time. For this lemma, and again in Section~\ref{sec:combined}, consider a complete degree-one twisted bolt, with the clock $\tau$ of Subsection~\ref{ss:clock}.

\begin{lemma}\label{lem:global-B}
On a complete degree-one twisted bolt, we have
\[
B(0)=1,\qquad 0<B(t)<1\quad(t>0),\qquad r^2(1+2\mu)<12.
\]
\end{lemma}
\begin{proof}
By Proposition~\ref{prop:clock},
\begin{equation}\label{eq:BV-flow}
\dot B=2(B^2+VB-2),\qquad
\frac{d}{d\tau}(V-1)=2\vt(V-1)+(1+\vt)^2 ,
\end{equation}
up to the bolt.

If $V\ge1$ at some time, then
\[
\frac{d}{d\tau}\bigl((V-1)e^{-2\int\vt\,d\tau}\bigr)=(1+\vt)^2e^{-2\int\vt\,d\tau}\ge0,
\]
so that $V\ge1$ at all later times. While $V\ge1$, we have
\[
\frac{d}{d\tau}(B-1)=2(B+2)(B-1)+2B(V-1)\ge2(B+2)(B-1),
\]
because $B>0$. The same integrating-factor argument shows that $B\ge1$ is preserved. So the region $\{V\ge1,\ B\ge1\}$ is forward invariant, including its boundary. No complete trajectory can enter it, since $B(t)\to0$ by Lemma~\ref{lem:Btail}.

At the bolt $B(0)=m=1$. If $V(0)\ge1$, the trajectory would start in the excluded region; hence $V(0)<1$, and
\[
\dot B(0)=2(1+V(0)-2)=2(V(0)-1)<0.
\]
So $B<1$ just after the bolt. At a first later time with $B=1$ we would have $\dot B\ge0$, hence $V\ge1$ by \eqref{eq:BV-flow}, and the trajectory would be in the excluded region. Thus $B<1$ at every positive time. Also $B>0$ there, since $\nu=qQ'>0$. Finally Proposition~\ref{prop:clock} gives $$V(0)=K(0)-\vt(0)=\frac{\mu r^2}{2}-2+\frac{r^2}{4},$$ so $V(0)<1$ is exactly $r^2(1+2\mu)<12$.
\end{proof}

Since $\Area(N)=\pi r^2$ and $R|_N=2-2\mu$ (Lemma~\ref{lem:boltvalues}), the bolt inequality reads $$\Area(N)\,(3-R|_N)<12\pi.$$ On the FIK shrinker the left side is $4\pi(1+\sqrt2)$.

\section{Comparison functions}\label{sec:weights}

By Proposition~\ref{prop:alternative}, a solution other than the FIK shrinker has $\vt<1$ on $(0,\infty)$, and then the mirror defect changes sign. By Proposition~\ref{prop:picone}, an excursion cannot close if it carries a positive function $h$ with $\mathfrak Lh\le0$. In this section we construct such a function on every excursion contained in $\{S>1/3\}$.

We use weights $h=\exp\int\kappa(S)\,dS$, which depend on $t$ only through $S$. For such weights the residual $q^3\mathfrak Lh/h$ depends only on $(S,B,w)$. The variable $K$ cancels (see Lemma~\ref{lem:kappa}), and the remaining terms can be written in these three variables (see Lemma~\ref{lem:residual}). The residual is quadratic in $w$, and the bound $B<1$ of Section~\ref{sec:clock} confines $(S,B)$ to an explicit region. We then show that the elementary weight $(3S-1)^{1/3}$ has negative residual wherever $1/3<S<1$ and $w<0$ (see Lemma~\ref{lem:combined-cuberoot}). This weight vanishes at $S=1/3$, which is why it can only be used on excursions inside $\{S>1/3\}$.

Throughout this section we use $w=\vt+1$, which is negative on $\mathcal E$, together with $\nu=(1-S)B$ and $P=\nu+S\vt$.

\subsection{Weights in the clock}\label{ss:kappa}
We first compute the residual of a weight whose logarithmic derivative in the clock is a function of $S$ alone.

\begin{lemma}\label{lem:kappa}
Let $h>0$ be $C^2$ on an interval where $\nu>0$, and suppose that $\kappa=d(\log h)/dS$ is a function of $S$. Then
\begin{equation}\label{eq:kappa}
\frac{q^3\mathfrak Lh}{h}=q^3\mathfrak L1+4S\nu^2\bigl(\kappa^2+\kappa_S\bigr)+4\nu^2\kappa-4S\nu\kappa\vt-8S(1-S)\kappa ,
\end{equation}
where $\kappa_S=d\kappa/dS$.
\end{lemma}
\begin{proof}
By the definition of $\mathfrak L$, and as $A+2y=F-x$, we infer

\[
\mathfrak Lh-h\,\mathfrak L1=\frac{h''-(F-x)h'}{q},
\]
so that

\[
\frac{q^3\mathfrak Lh}{h}=q^3\mathfrak L1+q^2\left(\frac{h''}{h}-(F-x)\frac{h'}{h}\right).
\]

We express everything through $h'/h$, using $h''/h=(h'/h)'+(h'/h)^2$. As $dS/dt=2p\nu/q^2$, we have $h'/h=2\kappa\nu p/q^2$. Moreover
\[
(p/q^2)'=(P-2Qq')/q^2=(P-2S\vt)/q^2
\]
and $p^2/q^2=S.$ Consequently,
\[
q^2\Bigl(\frac{h'}{h}\Bigr)^2=4S\nu^2\kappa^2,
\]
\[
q^2\Bigl(\frac{h'}{h}\Bigr)'=4S\nu(\kappa\nu)_S+2\kappa\nu(P-2S\vt),
\]
and, using $xp=P$ and $pF=2SK$, we get
\[
q^2(F-x)\frac{h'}{h}=2\kappa\nu(2SK-P).
\]
Adding the first two expressions, subtracting the third, and expanding $(\kappa\nu)_S=\nu\kappa_S+\kappa\nu_S$, we obtain
\begin{equation*}
q^2\left(\frac{h''}h-(F-x)\frac{h'}h\right)=4S\nu^2(\kappa^2+\kappa_S)+4S\nu\kappa\,\nu_S+2\kappa\nu(2P-2S\vt)-4SK\nu\kappa .
\end{equation*}
Finally, insert $$\nu_S=K-\vt-\frac{2(1-S)}{\nu},$$ which follows from \eqref{eq:clock1} because $\nu=(1-S)B$, and $2P-2S\vt=2\nu$. The term $4S\nu\kappa\nu_S$ becomes $4SK\nu\kappa-4S\nu\kappa\vt-8S(1-S)\kappa$, the two terms $\pm4SK\nu\kappa$ cancel, and \eqref{eq:kappa} follows.
\end{proof}

The variable $K$ enters this computation twice, through $\nu_S$ in the derivative of $h'/h$ and through $pF=2SK$ in the drift term, and the two contributions cancel exactly. This cancellation is what makes the residual of such weights depend only on $(S,B,w)$. We now write it explicitly in these variables.

\begin{lemma}\label{lem:residual}
For $h$ as in Lemma~\ref{lem:kappa}, put $\nu=(1-S)B$. Then
\begin{equation}\label{eq:Rk}
\frac{q^3\mathfrak Lh}{h}=\Omega_\kappa(S,B,w):=k_0+k_1\nu+k_2\nu^2-(k_3\nu-6S)\,w-2Sw^2,
\end{equation}
with
\begin{equation}\label{eq:kcoef}
\begin{aligned}
k_0&=4-8S-8S(1-S)\kappa, & k_1&=6+4S\kappa,\\
k_2&=-\frac1S+4\kappa+4S(\kappa^2+\kappa_S), & k_3&=2+4S\kappa .
\end{aligned}
\end{equation}
Moreover, for every real $w$, we have
\begin{equation}\label{eq:square}
\Omega_\kappa\le\gamma_0+\gamma_1\nu+\gamma_2\nu^2,
\end{equation}
where
\[
\gamma_0=4-\frac72S-8S(1-S)\kappa,\quad \gamma_1=3-2S\kappa,\quad \gamma_2=6S\kappa^2+6\kappa+4S\kappa_S-\frac1{2S}.
\]
\end{lemma}
\begin{proof}
By definition $P=\nu+S\vt=\nu-S+Sw$. Substituting this into \eqref{eq:L1} gives
\begin{align*}
q^3\mathfrak L1&=4+4(\nu-S+Sw)-3S-\frac{(\nu-S+Sw)^2}S-Sw^2\\
&=4+6\nu-8S-\frac{\nu^2}S+(6S-2\nu)w-2Sw^2 .
\end{align*}
Insert this and $\vt=w-1$ into \eqref{eq:kappa}. The $\kappa$-terms contribute
\[
4\nu^2\kappa+4S\nu\kappa-8S(1-S)\kappa+4S\nu^2(\kappa^2+\kappa_S)
\]
to the part without $w$, and $-4S\nu\kappa\,w$ to the part linear in $w$. Collecting powers of $\nu$ and $w$ gives \eqref{eq:Rk}.

As a function of $w$, $\Omega_\kappa$ is a concave quadratic. Its maximum over $w\in\R$ is attained at $w=-(k_3\nu-6S)/(4S)$ and equals
\[
k_0+k_1\nu+k_2\nu^2+\frac{(k_3\nu-6S)^2}{8S} .
\]
Since $k_3^2/(8S)=1/(2S)+2\kappa+2S\kappa^2$, expanding gives
\[
\gamma_0=k_0+\frac92S,\quad \gamma_1=k_1-\frac32k_3\quad \hbox{and} \quad\gamma_2=k_2+\frac{k_3^2}{8S},
\]
which proves \eqref{eq:square}.
\end{proof}

\subsection{The cube-root weight}\label{ss:cuberoot}
We use a weight that vanishes at $Q^2=1/3$. It is admissible on any nodal interval contained in $\{S>1/3\}$, and Section~\ref{sec:combined} shows that the first excursion lies there.

\begin{lemma}\label{lem:combined-cuberoot}
Let $1/3<S<1$ and $0<B<1$, and put $h_0(S)=(3S-1)^{1/3}$. Then $\mathfrak Lh_0<0$ whenever $w<0$. For $1/3<S\le1/2$ this holds for every $w$.
\end{lemma}
\begin{proof}
Here $\kappa=(\log h_0)_S=1/(3S-1),$ $\kappa_S=-3/(3S-1)^2$, and
\[
0<\nu=(1-S)B<1-S.
\]
For $1/3<S\le1/2$, maximizing the residual over $w$ gives a negative upper bound without a sign assumption on $w$. For $1/2\le S<1$, we instead use the excursion condition $w<0$.

We first consider $1/3<S\le1/2$. By \eqref{eq:square}, the residual is bounded above by $\gamma_0+\gamma_1\nu+\gamma_2\nu^2$ for every $w$. Substitution gives
\[
\begin{aligned}
\gamma_2&=\frac{15S^2-6S-1}{2S(3S-1)^2},\\
\gamma_0&=-\frac{5S^2-15S+8}{2(3S-1)},\\
\gamma_0+(1-S)\gamma_1&=-\frac{19S^2-35S+14}{2(3S-1)} .
\end{aligned}
\]
All three quantities are negative on $(1/3,1/2]$, since $3S-1>0$ there and:
\begin{itemize}
\item the numerator $15S^2-6S-1$ has derivative $30S-6>0$, so it increases to its value $-1/4$ at $S=1/2$;
\item the polynomials $5S^2-15S+8$ and $19S^2-35S+14$ have derivatives $10S-15<0$ and $38S-35<0$, so they decrease to their values $7/4$ and $5/4$ at $S=1/2$.
\end{itemize}
Thus the affine part $\gamma_0+\gamma_1\nu$ is negative at both ends of $[0,1-S]$, and the quadratic term is nonpositive throughout.

Now, suppose $1/2\le S<1$. Here we use $w<0$. By \eqref{eq:kcoef},
\[
\begin{aligned}
k_0&=4-8S-\frac{8S(1-S)}{3S-1}, & k_1&=6+\frac{4S}{3S-1},\\
k_2&=-\frac{5S^2-2S+1}{S(3S-1)^2}, & k_3&=2+\frac{4S}{3S-1}.
\end{aligned}
\]
Put $v=-w>0$. By \eqref{eq:Rk}, one obtains that
\[
\frac{q^3\mathfrak Lh_0}{h_0}=\Omega_0(\nu)+(k_3\nu-6S)\,v-2Sv^2,\qquad \Omega_0(\nu)=k_0+k_1\nu+k_2\nu^2 .
\]
Since $\nu<1-S$ and $k_3>0$, we infer
\[
k_3\nu-6S<k_3(1-S)-6S=-\frac{2(7S-1)(2S-1)}{3S-1}\le0,
\]
so the last two terms are negative and the residual is smaller than $\Omega_0(\nu)$. Next, $\Omega_0$ is concave, because $5S^2-2S+1>0$. Denote $\zeta=2S-1\in[0,1)$. A direct computation gives
\[
S(3S-1)^2\,\Omega_0'(1-S)=\frac\zeta2\bigl(15+30\zeta+19\zeta^2\bigr)\ge0,
\]
so $\Omega_0$ is nondecreasing on $[0,1-S]$, and $\Omega_0(\nu)\le \Omega_0(1-S)$ there. Finally,
\begin{eqnarray*}
16\,S(3S-1)^2\,\Omega_0(1-S)&=&-3+16\zeta-14\zeta^2-136\zeta^3-119\zeta^4\nonumber\\&=& -(1-4\zeta)^2(3+8\zeta)-\zeta^2(30+8\zeta+119\zeta^2),
\end{eqnarray*}
and $(1-4\zeta)^2$ and $\zeta^2$ do not vanish simultaneously. Hence the right side is negative for $\zeta\ge0$, and so is the residual.
\end{proof}

\section{Delaying the first zero and the proof of the main results}\label{sec:combined}
By Proposition~\ref{prop:alternative}, a solution other than the FIK shrinker has $\vt<1$, and its mirror defect becomes negative on a first excursion by Proposition~\ref{prop:excursion}. Lemma~\ref{lem:combined-cuberoot}, combined with Proposition~\ref{prop:picone}, rules out such an excursion as soon as it lies in $\{S>1/3\}$, where the weight $(3S-1)^{1/3}$ is positive. The difficulty is that $S$ vanishes at the bolt, so a priori the excursion might begin where this weight is not positive. This section shows that it cannot. The squared Hopf ratio grows at a definite rate in the clock (see Lemma~\ref{lem:combined-growth}), while the mirror defect stays positive at least until clock time $\frac12\log2$ (see Lemma~\ref{lem:combined-delay}). Together they give $S>7/20$ at the first zero. The value $7/20$ is a convenient rational bound, not an optimal geometric threshold; all that matters is that it exceeds $1/3$. Subsection~\ref{ss:final} then completes the proof of Theorem~\ref{thm:main} and removes the assumption of simple connectivity. Theorem \ref{thm:U2} is proved in Subsection \ref{ss:U2}.

\subsection{Growth of the squared Hopf ratio}
Throughout this section we consider a complete twisted bolt of degree one on the branch $\vt<1$; by Propositions~\ref{prop:degree} and~\ref{prop:alternative}, this is the only case left. Off the bolt this branch satisfies
\[
\vt<1,\qquad K=\frac{Fq^2}{2p}>0,\qquad 0<B<1 .
\]
The first inequality is Proposition~\ref{prop:alternative}. The second holds because $F>0$ off the bolt (Proposition~\ref{prop:degree}), and the third is Lemma~\ref{lem:global-B}. We work with the clock of Subsection~\ref{ss:clock}, so that
\[
d\tau=z\,dt,\quad \tau(0)=0,\quad S=Q^2,\quad \nu=(1-S)B,\quad \dot S=2\nu,\quad V=K-\vt ,
\]
where dots denote $d/d\tau$.

The comparison in Lemma~\ref{lem:combined-growth} takes place on the whole half-line, so we first show that the clock runs to infinity. From $q'=Q\vt\le Q<1$ we get $q(t)\le r+t$, and $Q$ is increasing by Proposition~\ref{prop:Q}. Hence, for $t\ge t_0>0$,
\[
z(t)=\frac{Q(t)}{q(t)}\ge\frac{Q(t_0)}{r+t},
\]
whose integral diverges. Thus $t\mapsto\tau$ maps $[0,\infty)$ onto $[0,\infty)$, so integrating up to $\tau=\infty$ requires no further information about the end. Our first estimate makes the growth of $S$ in this clock quantitative.

\begin{lemma}\label{lem:combined-growth}
On the branch $\vt<1$, for every $\tau>0$,
\[
S(\tau)>\frac{3-2e^{-2\tau}-e^{-4\tau}}5 .
\]
\end{lemma}
\begin{proof}
Write \eqref{eq:BV-flow} as
\[
\dot B=2(B^2+VB-2),\qquad
\dot V=2(V+1)-\Psi,\qquad
\Psi=(1-\vt)(K+V+1).
\]
The second equation is equivalent to the second identity in \eqref{eq:BV-flow}. Indeed, taking into account that $K+V+1=2V+1+\vt$, one deduces that
\begin{align*}
2(V+1)-\Psi&=2V+2-(1-\vt)(2V+1+\vt)\\
&=2\vt V+\vt^2+1\\
&=2\vt(V-1)+(1+\vt)^2 .
\end{align*}
Since $\vt<1$ and $K>0$, we have $K+V+1=2K+1-\vt>0$, and hence $\Psi>0$. So $(V+1)e^{-2\tau}$ decreases, and the bolt inequality $V(0)<1$ of Lemma~\ref{lem:global-B} gives
\[
V<\bar V:=2e^{2\tau}-1\qquad(\tau\ge0).
\]
Let $Y=1-S$. By \eqref{eq:clock1}, $\dot Y=-2BY<0$ and
\[
\ddot Y=-2\dot BY-2B\dot Y=-4(B^2+VB-2)Y+4B^2Y=2V\dot Y+8Y .
\]
For the operator $\mathcal A=d^2/d\tau^2-2\bar V\,d/d\tau-8$ this gives $\mathcal AY=2(V-\bar V)\dot Y>0$. On the other hand, the function
\[
\bar Y=\frac{2+2e^{-2\tau}+e^{-4\tau}}5
\]
satisfies $\mathcal A\bar Y=0$ and $\bar Y(0)=1=Y(0)$, as a direct differentiation shows. 

For $\epsilon>0$ put $\varphi_\epsilon=Y-\bar Y-\epsilon e^\tau$. As $\mathcal Ae^\tau=-(7+2\bar V)e^\tau<0$, we have $\mathcal A\varphi_\epsilon>0$. Moreover $\varphi_\epsilon(0)<0$, and $\varphi_\epsilon<0$ for large $\tau$, because $Y$ and $\bar Y$ are bounded and the clock runs to infinity. If $\varphi_\epsilon$ attained a nonnegative maximum at some $\tau>0$, then $\dot\varphi_\epsilon=0$ and $\ddot\varphi_\epsilon\le0$ there, so $$\mathcal A\varphi_\epsilon\le-8\varphi_\epsilon\le0,$$ which is a contradiction. Hence $\varphi_\epsilon<0$, and letting $\epsilon\to0$ gives $Y\le\bar Y$. If $Y=\bar Y$ at some $\tau>0$, then $Y-\bar Y$ attains its maximum $0$ there, and the same argument gives $\mathcal A(Y-\bar Y)\le0$, which contradicts $\mathcal A(Y-\bar Y)=\mathcal AY>0$. Therefore $1-S=Y<\bar Y$ for $\tau>0$, which is the assertion.
\end{proof}

\subsection{The first zero of the mirror defect}
\label{sectionmirrordefect}
Let $\alpha=\vt(0)$. By Proposition~\ref{prop:clock}, $K(0)=\mu r^2/2>0$, and the bolt inequality of Lemma~\ref{lem:global-B} reads $$V(0)=K(0)-\alpha<1.$$ Thus $0<K(0)<1+\alpha$, so $\alpha>-1$. Also $\alpha\le1$ by continuity, since $\vt<1$ for $t>0$; the case $\alpha=1$ is excluded in the proof of Lemma~\ref{lem:combined-delay}. Proposition~\ref{prop:excursion} therefore gives a first zero $t_*>0$ of $w=1+\vt$, followed by an exit at finite distance. Here, denote $\tau_*=\tau(t_*)$. We now show that this first zero occurs only after $S$ has passed $7/20$.

\begin{lemma}\label{lem:combined-delay}
The first zero satisfies $\tau_*>\frac12\log2$ and $S(t_*)>7/20$.
\end{lemma}
\begin{proof}

To begin with, we determine the sign of $\dot c$. Before the first zero, that is, for $0<t<t_*$, we have $w>0$ and $\vt<1$, so $-1<\vt<1$. By \eqref{eq:riccati}, $\Phi'=2\sigma z^2c\,(\vt^2-1)<0$ there. As $\Phi$ vanishes at $t=0$ (Lemma~\ref{lem:flux}), we get $\Phi=\sigma c'<0$, and hence $c'<0$ and $\dot c=c'/z<0$ on $(0,t_*)$.

Recall from Proposition~\ref{prop:clock} that $$K=Lc, \quad \dot L=2\vt L \quad \hbox{and} \quad \dot\vt=L\dot c+\vt^2-1.$$ In particular, since $L\dot c<0$ and $\vt^2<1,$ we have $\dot\vt<0$ on $(0,\tau_*)$. So $\vt$ decreases, and $\vt\le\alpha$ before entry.

We shall bound $K$ by an explicit function depending only on the initial value $\alpha$. Set $\delta=\max(\alpha,0)$ and $k(\tau)=(1+\alpha)e^{2\delta\tau}$, so that $k(0)=1+\alpha$ and $\dot k=2\delta k$. Since $c=F/p>0$ and $\dot c<0$, we see that
\[
\frac{\dot K}K=\frac{\dot L}L+\frac{\dot c}c<2\vt\le2\alpha\le2\delta=\frac{\dot k}k .
\]
As $K(0)<1+\alpha=k(0)$, we then get $K<k$ on $[0,\tau_*)$.

A first zero of $w$ would force the integral of $-\dot w/w$ to diverge. We therefore seek an upper bound for this logarithmic decay rate before a fixed clock time. Set $\ell=-\dot w/w$ and
\[
\xi=\frac\nu S=\frac{x-y}z>0;
\]
the second expression follows from $\nu=qQ'$ and $Q'/Q=x-y$, and $\xi>0$ because $Q'>0$. By using $x\sim1/t$ and $z=O(t)$, one deduces that near the bolt $\xi$ is unbounded.

Next, it follows from \eqref{eq:clock2} that
\[
\ell=-\frac{\dot\vt}{1+\vt}=1-\vt-\frac{L\dot c}{1+\vt}>1-\vt>0,
\]
because $L>0$, $\dot c<0$ and $1+\vt>0$. For the initial value, $\Phi'=O(t^5)$ by \eqref{eq:riccati}, since $\sigma\asymp t^3$ and $z=O(t)$ at the bolt. Thus $\Phi=O(t^6)$ and $c'=O(t^3)$. Since $z=t/r^2+O(t^3)$ at the degree-one bolt, we have $\dot c=c'/z=O(t^2)\to0$. As $1+\alpha>0$, it follows that $\ell(0)=1-\alpha$.

To estimate $\dot\ell$, we first express the flux equation in \eqref{eq:riccati} in the clock variable $\tau$. Since $c'=z\dot c$, it becomes
\[
(\sigma z\dot c)'=2\sigma z^2(\vt^2-1)c.
\]
Dividing by $\sigma z^2$ and using
\[
\sigma z=e^{-f}p^4,\qquad
\frac{d}{d\tau}\log(\sigma z)
=\frac{4x-F}{z}
=4\xi+4\vt-2K,
\]
we obtain
\begin{equation}\label{eq:delay-clock-flux}
\ddot c+(4\xi+4\vt-2K)\dot c
=2(\vt^2-1)c.
\end{equation}

Next, differentiating the identity $\dot\vt=L\dot c+\vt^2-1$ in \eqref{eq:clock2} gives
\[
\ddot\vt=\dot L\dot c+L\ddot c+2\vt\dot\vt.
\]
Substituting~\eqref{eq:delay-clock-flux} and using $\dot L=2\vt L$, $Lc=K$, and $L\dot c=\dot\vt+1-\vt^2$, we get
\begin{equation}\label{eq:delay-theta}
\ddot\vt+(4\xi-2K)\dot\vt
=2(2\xi+\vt)(\vt^2-1).
\end{equation}

Finally, since $w=1+\vt$ and $\ell=-\dot w/w$, one sees that
\[
\dot\ell=\ell^2-\frac{\ddot\vt}{w}.
\]
Using~\eqref{eq:delay-theta} together with $\dot\vt=-\ell w$ and $\vt^2-1=(\vt-1)w$ yields
\begin{equation}\label{eq:delay-ell}
\dot\ell
=\ell^2+2K\ell+2\vt(1-\vt)
-4\xi\bigl(\ell-(1-\vt)\bigr).
\end{equation}
Here $K<k$, $\ell>1-\vt>0$, and $\xi>0$. Moreover, we have $\vt(1-\vt)\le\delta\ell,$ which is immediate when $\vt\le0$, while for $\vt>0$ it follows from $\vt\le\delta$ and $1-\vt<\ell$. Consequently, \eqref{eq:delay-ell} guarantees
\begin{equation}\label{eq:delay-ell-bound}
\dot\ell\le\ell^2+2(k+\delta)\ell.
\end{equation}

To absorb the $\delta$-term, set $v=\ell/k$ and $s(\tau)=\int_0^\tau k$. Taking into account that $k(\tau)=(1+\alpha)e^{2\delta\tau}$, we have
\[
s(\tau)=
\begin{cases}
(1+\alpha)\tau, & \delta=0,\\[4pt]
\displaystyle
\frac{(1+\alpha)\bigl(e^{2\delta\tau}-1\bigr)}{2\delta},
& \delta>0.
\end{cases}
\]
As $ds/d\tau=k$ and $\dot k=2\delta k$, one deduces that
\[
\frac{dv}{ds}=\frac{\dot\ell-2\delta\ell}{k^2}\le\frac{\ell^2+2k\ell}{k^2}=v(v+2),\qquad v(0)=\frac{1-\alpha}{1+\alpha}\ge0 ;
\]
the terms involving $\delta$ cancel. The inequality is used only for $0<\tau<\tau_*$, where all coefficients are finite; the singular coefficient $\xi$ has already been discarded, and $\ell$, $v$ extend continuously to $\tau=0$.

Let $\bar v(s)$ be the solution of $\bar v'=\bar v(\bar v+2)$ with $\bar v(0)=v(0)$. Since the right-hand side is locally Lipschitz, the scalar comparison principle gives $v(\tau)\le\bar v(s(\tau))$ for $\tau<\tau_*$, provided that $s(\tau)$ lies within the interval of existence of $\bar v$. If $\alpha=1$, then $v(0)=0$, so $\bar v\equiv0$ and $v\le0$ on $(0,\tau_*)$, which contradicts $\ell>1-\vt>0$. Hence $\alpha<1$, so that $v(0)>0$ and $\bar v$ is strictly increasing. By separation of variables, this interval is $[0,s_{\rm b})$, where
\[
s_{\rm b}=\int_{v(0)}^\infty\frac{d\bar v}{\bar v(\bar v+2)}
=\frac12\log\frac{3+\alpha}{1-\alpha}
=\operatorname{arctanh}\frac{1+\alpha}{2}.
\]

Put $\tau_0=\frac12\log2$ and $\zeta=(1+\alpha)/2\in(0,1)$, so that $s_{\rm b}=\operatorname{arctanh}\zeta>\zeta$. We claim $s(\tau_0)\le\zeta$. If $\alpha\le0$, then $\delta=0$ and $s(\tau_0)=(1+\alpha)\tau_0=\zeta\log2<\zeta$. If $0<\alpha<1$, then $\delta=\alpha$ and
\[
s(\tau_0)=(1+\alpha)\,\frac{e^{2\alpha\tau_0}-1}{2\alpha}=\zeta\,\frac{2^\alpha-1}{\alpha}\le\zeta ,
\]
because $2^\alpha\le1+\alpha$ for $0\le\alpha\le1$ by convexity. Hence $s(\tau_0)<s_{\rm b}$.

Now, suppose $\tau_*\le\tau_0$. As $s$ is increasing, $s(\tau)\le s(\tau_0)<s_{\rm b}$ on $[0,\tau_*)$. By using that $\bar v$ is increasing, we infer
\[
v\le\bar v(s(\tau))\le\bar v(s(\tau_0))<\infty
\]
there, so $\ell=kv\le k(\tau_0)\,\bar v(s(\tau_0))$ is bounded on $[0,\tau_*)$. From this, it follows that
\[
w(\tau)=w(0)\exp\left(-\int_0^\tau\ell\right)\quad \hbox{with}\quad w(0)=1+\alpha>0
\]
would have a positive limit at $\tau_*$, contradicting $w(\tau_*)=0$. Consequently, $\tau_*>\tau_0$.

Finally, $S$ increases in $\tau$ and $e^{-2\tau_0}=1/2$, so Lemma~\ref{lem:combined-growth} yields
\[
S(\tau_*)>S(\tau_0)>\frac{3-2\cdot\frac12-\frac14}{5}=\frac{7}{20},
\] as asserted. 
\end{proof}

\subsection{Proof of Theorem~\ref{thm:main}}\label{ss:final}

\begin{proof}
Let $(M^4,g,f)$ satisfy the hypotheses of Theorem~\ref{thm:main} and first suppose that $M$ is simply connected. Proposition~\ref{prop:degree} reduces the problem to a degree-one twisted bolt, with $F>0$ off the bolt. Moreover, $M^4$ is diffeomorphic to the total space of $\mathcal O(-1)\to\CP^1,$ up to orientation. By Proposition~\ref{prop:alternative}, either $\vt\equiv1$ or $\vt<1$ on $(0,\infty)$.

Suppose that $\vt<1$. As established at the beginning of Subsection~\ref{sectionmirrordefect}, $\vartheta(0)>-1$, so Proposition~\ref{prop:excursion} provides a first excursion $(t_*,\,t_2)$ with $0<t_*<t_2<\infty.$ It follows from Proposition~\ref{prop:Q} that $S$ is strictly increasing in $t$, and hence, Lemma~\ref{lem:combined-delay} gives $7/20<S<1$ on the closed interval $[t_*,t_2]$. There the weight
\[
h=(3S-1)^{1/3}
\]
is positive and $C^2$, since $S$ is smooth and $3S-1>1/20$. On $(t_*,t_2)$ we have $w<0$, and $0<B<1$ by Lemma~\ref{lem:global-B}. Thus, Lemma~\ref{lem:combined-cuberoot} gives $\mathfrak Lh<0$ there, and Proposition~\ref{prop:picone} excludes $w(t_2)=0$, contradicting that $t_2$ is an exit.

This contradiction excludes the non-K\"ahler branch. Hence $\vt\equiv1$, or equivalently $qq'=p,$ and Proposition~\ref{prop:kahler} identifies the metric with the FIK shrinker on $\mathcal O(-1)\to\CP^1$. For the normalization \eqref{eq:soliton}, we have $r^2=4.$ Moreover, since $F=f'>0$ off the bolt, the zero section is the minimum set of $f$ and has area $\pi r^2=4\pi$.

It remains to remove the assumption that $M$ is simply connected. To this end, let $\pi\colon\widetilde M\to M$ be the universal covering, and equip $\widetilde M$ with the pulled-back data
\[
\tilde g=\pi^*g,\quad \tilde f=f\circ\pi,\quad \tilde J=\pi^*J\quad \hbox{and}\quad \tilde u=u\circ\pi.
\]
As $\pi$ is a local isometry, $(\widetilde M,\tilde g,\tilde f)$ is again a locally irreducible GSRS, the metric $e^{2\tilde u}\tilde g=\pi^*(e^{2u}g)$ is K\"ahler for $\tilde J$, and $\tilde f$ is nonconstant. A connected component of a regular level set of $\tilde f$ is mapped by $\pi$ into a connected component of a regular level set of $f$, on which $|\nabla f|^2$ is constant; as $|\nabla\tilde f|^2=|\nabla f|^2\circ\pi$, the potential $\tilde f$ is leafwise transnormal. Thus the lifted soliton satisfies \textup{\textbf{(H)}}, and the simply connected case identifies $(\widetilde M,\tilde g)$ with the FIK shrinker, whose zero section $N$ is the minimum set of $\tilde f$.

The following argument also applies to Theorem~\ref{thm:U2}, since it uses only the metric and the lifted potential. The deck group $\mathcal D$ is finite by \cite{Wylie08} and acts freely on $N$ since it preserves $\tilde f$. Thus the covering $p\colon N\to N/\mathcal D$ has degree $d=|\mathcal D|$ dividing $\chi(N)=2$. The normal bundle $E$ of $N/\mathcal D$ in $M$ pulls back to the underlying real plane bundle of $\mathcal O(-1)$, whose Euler number is odd. Hence, with mod-two fundamental classes,
\[
1=\langle w_2(p^*E),[N]_2\rangle
 =d\,\langle w_2(E),[N/\mathcal D]_2\rangle\pmod2.
\]
Thus $d$ is odd, so $d=1$.
\end{proof}

\subsection{Proof of Corollary~\ref{cor:reducible}}
\label{sec:cor:reducible}
\begin{proof}
The locally irreducible case is Theorem~\ref{thm:main}. Otherwise de Rham's theorem splits the universal cover $(\widetilde M,\tilde g)$ as a Riemannian product, and the lifted potential $\tilde f$ splits with it. Each factor is thus a complete, simply connected shrinker of dimension at most three, and the low-dimensional classification and noncompactness leave $\widetilde M=\R^4$, $\mathbb S^2\times\R^2$ or $\mathbb S^3\times\R$. Moreover, the deck group $\mathcal D$ preserves $\tilde f$ and the lifted complex structure $\tilde J$.

On $\R^4$ every deck transformation fixes the unique minimum point of $\tilde f$, so $\mathcal D$ is trivial.

On $\mathbb S^2\times\R^2$, let $\omega_1,\omega_2$ be the area forms of the factors. The Gaussian curvatures have nonzero sum, so $W^\pm\neq0$, with simple eigenline spanned by $\omega_1\pm\omega_2$. These eigenlines are conformally invariant, and for the K\"ahler metric $e^{2\tilde u}\tilde g$ the K\"ahler form spans the simple eigenline of the half Weyl tensor of its complex orientation \cite{Derdzinski}. Hence $\omega_{\tilde J}$ is a multiple of $\omega_1\pm\omega_2$, and the minimum sphere $\mathbb S^2\times\{0\}$ of $\tilde f$ is $\tilde J$-complex. A deck transformation maps this sphere to itself and preserves $\tilde J$, so it restricts to a holomorphic, hence orientation-preserving, isometry of a round sphere. Such an isometry has a fixed point, and again $\mathcal D$ is trivial.

On $\mathbb S^3\times\R$, identify the $\mathbb S^3$ factor with the unit sphere of $\C^2$ and center the line coordinate, so that $$\tilde g=dt^2+4g_{\mathbb S^3(1)}\qquad\hbox{and}\qquad \tilde f=\frac{t^2}{4}+\frac32.$$ Deck transformations preserve the Ricci eigenspaces and $\tilde f$, so each has the form $(x,t)\mapsto(\sigma x,\epsilon t)$ with $\sigma\in O(4)$ and $\epsilon=\pm1$. For one other than the identity, freeness on the slice $\{t=0\}$ shows that $\sigma$ has no eigenvalue $1$, hence $\det\sigma=1$, and preserving the orientation of $\tilde J$ then forces $\epsilon=1$. So $\mathcal D$ acts freely on the sphere and trivially on the line, and it is finite, as the sphere is compact.

To identify this action, consider the conformal map $\Phi(x,t)=e^{t/2}x$ onto $\R^4\setminus\{0\}$, which satisfies $$\Phi^*g_{\mathrm{euc}}=\frac14e^{t}\tilde g\qquad\hbox{and}\qquad\Phi\circ\gamma=\sigma\circ\Phi.$$ By \cite{SV09}*{Theorem~1.3}, the orthogonal complex structure $\Phi_*\tilde J$ is the image of a constant one under a conformal transformation of $\mathbb S^4=\R^4\cup\{\infty\}$, so it extends across $0$ or across $\infty$. Every $\sigma$ fixes that point and preserves the extended structure there, and in inversion coordinates at $\infty$ its differential is again $\sigma$. Hence all of $\mathcal D$ preserves one orthogonal complex structure on $\R^4$, and $\mathcal D$ is conjugate into $U(2)$.

Conversely, the first three models are K\"ahler, and their potentials depend only on the distance to the zero section, to the origin and to $\mathbb S^2\times\{0\}$, respectively. On the cylinder, $\frac14e^{t}\tilde g=\Phi^*g_{\mathrm{euc}}$ is K\"ahler for $\Phi^*J_0$, and $\Phi$ is $U(2)$-equivariant. The complex structure, the conformal factor and the leafwise transnormal potential $\frac{t^2}4+\frac32$ therefore descend to every quotient in (iv). Finally, only the FIK shrinker is locally irreducible, and the scalar curvature equals $0$, $1$ and $3/2$ in (ii), (iii) and (iv).
\end{proof}

\subsection{Proof of Theorem~\ref{thm:U2}}\label{ss:U2}

\begin{proof}
By the argument at the end of the proof of Theorem~\ref{thm:main} in Subsection~\ref{ss:final}, it suffices to work on the universal cover, still denoted by $(M^4,\,g,\,f)$. All isometries preserve $f$ by Subsection~\ref{ss:identities}, so the isometry group of $M$ is compact by
\cite{MySt} and the argument in the proof of Proposition~\ref{prop:global}. The infinitesimal generators of the original action lift
to complete Killing fields on the universal cover. Since
the covering map is a local isometry, their lifts span
a three-dimensional subspace at every point lying over
a principal orbit. Therefore, the principal orbits of the
identity component of the isometry group have dimension
at least three and, since $f$ is invariant and nonconstant by \eqref{eq:CZ}, at most three.

Choose a connected closed subgroup of least dimension with the same orbits. By Donovan \cite{Don25}*{Theorem~2.12 and Table~3}, either its Lie algebra is $\mathfrak u(2)$ or we have an $SU(2)$-action, possibly through $SO(3)$. In the latter case, the orbit space is a line or a ray starting at a nut or a bolt. Then, by \cite{Don25}*{Theorem~3.1}, pulling the principal orbits back to $SU(2)$ gives, in a fixed left-invariant coframe,
\[
g=dt^2+\sum_{i=1}^3 a_i^2\sigma_i^2,\qquad
d\sigma_i=-2\sigma_j\wedge\sigma_k
\]
for cyclic $(i,j,k)$. Now set $$L_i=\frac{a_i'}{a_i},\,\, H=\sum_i L_i,\,\,D=\sum_i L_i^2,\,\,A=f'-H\,\,\,\,\hbox{and}\,\,\,\,\frac{ds}{dt}=\rho=\frac{e^f}{a_1 a_2 a_3}.$$ The normal equation gives $A'=\frac12+D$ and $H^2\le3D$ by Cauchy--Schwarz. Thus, as in the proof of Lemma~\ref{lem:shape}, one deduces that $$|\log a_i|=O\left(\sqrt{|t|}\right)$$ at each infinite end. It then follows from \eqref{eq:CZ} that $\rho\to\infty$ there, so $\log(a_i/a_j)=o(|s|)$.

Subtracting the tangential equations \cite{Don25}*{Eq.~(6)} and using $\rho'/\rho=A$, we obtain
\[
\frac{d^2}{ds^2}\log\frac{a_i}{a_j}
=4e^{-2f}\left(a_i^2-a_j^2\right)\left(a_i^2+a_j^2-a_k^2\right).
\]
At a bolt, let $a_1$ be the collapsing radius and put $I=\{2,3\}$; otherwise put $I=\{1,2,3\}$. Consider
\[
E=\log\frac{\max_i a_i}{\min_{j\in I}a_j}.
\]
We claim that $E$ is convex in $s$; compare \cite{DeWaShrink}*{Proposition~4.3}. Otherwise, for some chord $\ell$ of $E$, the difference $E-\ell$ has a positive interior maximum. There $E>0$ since $\ell\ge0$. Choose $i,j$ realizing the maximum and minimum in the definition of $E$. Then $\log(a_i/a_j)-\ell$ has a local maximum, whereas its second derivative is positive since $a_i>a_j$ and $a_i\ge a_k$.

Since $E=o(|s|)$ at each infinite end, convexity rules out positive secant slopes on a ray and forces $E$ to be constant on a line. A positive constant is impossible by the same maximum argument. On a ray, $E\to0$ at the singular orbit, since $a_i\sim t$ at a nut and $a_1\to0$, $a_2,a_3\to r>0$ at a bolt \cite{Don25}*{Eqs.~(8)--(9)}. Thus $E\equiv0$ in all cases.

On a line or at a nut all three radii coincide, which is excluded as in the proof of Proposition~\ref{prop:Q}. At a bolt $a_2=a_3$, so the right circle $K/\mathbb Z_m$ on $SU(2)/\mathbb Z_m$, where $K=U(1)$ is the bolt isotropy, acts isometrically. It extends by fiber rotations on $SU(2)\times_K\C$ and commutes with the left action. After dividing out the finite kernel we therefore have an effective action with Lie algebra $\mathfrak u(2)$.

We are thus in the setting of Lemma~\ref{lem:orbits}. Therefore, Proposition~\ref{prop:degree} and the simply connected argument in Subsection~\ref{ss:final} identify the lifted soliton with the FIK shrinker, which finishes the proof. 
\end{proof}

\vspace{0.10cm}
\textbf{AI disclosure:} During the preparation of this paper, the authors used AI tools to revise the text, organize the presentation of results, simplify several arguments in Sections~\ref{sec:reduction}--\ref{sec:combined}, refine some computations made by the authors for the single weight test function of Subsection~\ref{ss:cuberoot}, and explore the orbit ratio comparison in Subsection~\ref{ss:U2}. The authors have checked all arguments and computations and take full responsibility for the mathematical content.

\end{document}